\documentclass[12pt]{article}
\usepackage[T1]{fontenc}
\usepackage[utf8]{inputenc}
\usepackage{lmodern}
\usepackage[letterpaper,margin=1in]{geometry}
\usepackage{amsmath,amssymb,amsthm,mathtools}
\usepackage{graphicx,booktabs,array,longtable,enumitem}
\usepackage{wrapfig}
\usepackage[font=small,labelfont=bf]{caption}
\usepackage[dvipsnames]{xcolor}
\usepackage{microtype}
\usepackage{hyperref}
\hypersetup{hypertexnames=false,hidelinks,pdftitle={Symmetric Term Sparsity},pdfauthor={Daniel Brosch and Johannes Schmucker}}
\graphicspath{{figures/}}
\newtheorem{theorem}{Theorem}[section]
\newtheorem{lemma}[theorem]{Lemma}
\newtheorem{corollary}[theorem]{Corollary}

\theoremstyle{definition}
\newtheorem{definition}[theorem]{Definition}
\newtheorem{example}[theorem]{Example}
\theoremstyle{remark}
\newtheorem{remark}[theorem]{Remark}
\newcounter{algorithm}
\newenvironment{algorithm}[1]{\par\medskip\refstepcounter{algorithm}\noindent\begin{minipage}{\linewidth}\hrule\smallskip\textbf{Algorithm \thealgorithm. #1}\par\smallskip}{\smallskip\hrule\end{minipage}\par\medskip}
\numberwithin{equation}{section}

\usepackage{csquotes}            %
\usepackage[
  sortcites,
  backend=biber,
  style=numeric,              %
  sorting=nyt,
  giveninits=true,
  eprint=false, url=false, doi=false, isbn=false,
  maxbibnames=9
]{biblatex}
\AtEveryBibitem{%
  \clearfield{month}%
  \clearfield{day}%
  \clearlist{language}%
}

\newcommand{\R}{\mathbb R}
\newcommand{\RR}{\mathbb R}
\newcommand{\N}{\mathbb N}
\newcommand{\CC}{\mathbb C}

\renewcommand{\O}[1]{O(#1)}
\renewcommand{\t}[1]{\mathrm{#1}}
\newcommand{\abs}[1]{\lvert#1\rvert}

\newcommand{\aut}[1]{\operatorname{Aut}(#1)}
\newcommand{\stab}[2]{\operatorname{Stab}_{#1}(#2)}
\newcommand{\reynolds}[2]{\mathcal R_{#1}(#2)}
\newcommand{\commutant}[1]{\operatorname{Comm}(#1)}
\newcommand{\EndG}[2]{\operatorname{End}_{#1}(#2)}
\newcommand{\End}[1]{\operatorname{End}(#1)}
\newcommand{\sym}[1]{\mathbb S_{#1}}

\newcommand{\acts}{\curvearrowright}

\setlist{itemsep=2pt,topsep=4pt}
\providecommand{\email}[1]{\href{mailto:#1}{\texttt{#1}}}
\title{Symmetric Term Sparsity}
\author{Daniel Brosch\thanks{Department of Mathematics, University of Klagenfurt, 9020 Klagenfurt am W\"orthersee, Austria (\email{daniel.brosch@aau.at}), and Department of Mathematics and Statistics, UiT The Arctic University of Norway, 9037 Troms\o{}, Norway (\email{daniel.brosch@uit.no}).}
\and Johannes Schmucker\thanks{Department of Mathematics, University of Klagenfurt, 9020 Klagenfurt am W\"orthersee, Austria (\email{johannes.schmucker@aau.at}).}}
\date{}

\begin{document}
\maketitle

\begin{abstract}
We study polynomial optimization problems that exhibit both symmetry and term sparsity and propose a framework for exploiting these two structures simultaneously in moment-SOS relaxations. The main idea is to modify the term-sparsity approach such that all chordal extensions preserve a prescribed symmetry group. This allows us to apply symmetry reduction to the resulting sparse semidefinite blocks.

To this end, we investigate the structure of chordal graphs equipped with a group action. Building on these results, we develop an algorithm for constructing symmetry-preserving chordal extensions, and show how the symmetries of the resulting maximal cliques can be exploited individually. We specialize the framework to the natural action of the symmetric group $S_n$ on the variables and show that the graphs stabilize with respect to chordality once the number of variables is sufficiently large. We further compare our approach with an approach that constructs term-sparsity graphs in a symmetry-adapted basis and illustrate the potential benefits of combining symmetry and term sparsity on several benchmark instances.

\medskip\noindent\textbf{Keywords:} polynomial optimization, term sparsity, symmetry reduction, moment-SOS hierarchy, chordal graphs, semidefinite programming

\noindent\textbf{MSC codes:} 90C23, 90C22, 05C25, 20C30
\end{abstract}

\section{Introduction}\label{sec:preliminaries}

\emph{Polynomial optimization problems (POPs)} arise in many real-world settings where objectives and constraints can be modeled as polynomials.
They underpin key advances across mathematics and computer science, including combinatorial optimization~\cite{Lovasz2003SDPCombinatorial}, probability theory~\cite{Bertsimas2005ProbTheory}, dynamical systems~\cite{Anderson2015DynamicalSystems}, operations research and transportation engineering~\cite{Ahmadi2015OR}, quantum computing~\cite{Gribling2018Quantum}, and deep learning~\cite{yang2025verifyingpropertiesbinaryneural}. In general, these nonconvex problems are NP-hard, thus making them computationally challenging. A standard approach to tackle them is the \emph{moment–sums-of-squares (moment-SOS) hierarchy} of Lasserre and Parrilo \cite{Las01, Parillo2000thesis}, which approximates POPs via \emph{semidefinite programming problems (SDPs)} that can, under mild assumptions, be solved numerically up to any desired accuracy in polynomial time. The hierarchy comes with convergence guarantees under an Archimedean assumption on the constraint polynomials. In practice, however, the relaxations frequently grow too large as the number of variables or the level of the hierarchy is increased, typically limiting this approach to small to medium-sized problems.

Naturally, the question arises how one can mitigate this bottleneck, especially if the problem admits certain structural properties that can be exploited. In this work, we will focus on two structures that frequently occur in practice, namely \emph{symmetry} and \emph{sparsity}, and how they can be used simultaneously to reduce computational complexity.

\paragraph{Symmetry.} Symmetry reduction is a successfully applied technique in semidefinite programming and polynomial optimization. This goes back to the work of Gatermann and Parrilo \cite{GatermannParillo2002}, and de Klerk, Pasechnik, and Schrijver \cite{deKlerk2007symreduction}, who initiated block-diagonalization based on representation theory for SDPs with symmetry (see also \cite{riener_exploiting_2013}). Surveys of this method can be found for instance in \cite{Vallentin2009,Bachoc2012invariant,mostrou2023symmetries}, and some applications are given in \cite{Kaluba2019,delaat2024optimalityuniquenessd4root,Brosch2022thesis,Bachoc2006kissing,deKlerk2010QAP}.

However, besides the representation-theoretic approach, there are other ways to exploit symmetry in polynomial optimization as well. For instance one can use the fact that for an optimal solution to a symmetric polynomial optimization problem the whole orbit of the solution is optimal, and hence the optimization problem can be rewritten in terms of the orbit space~\cite{riener_exploiting_2013}, using a theorem of Procesi and Schwarz~\cite{ProcesiSchwarz1985}. In the special case of the symmetric group~$S_n$, another possibility is to exploit the so-called degree and half-degree principle~\cite{Timofte2003degree,Riener2012degree} to transform the original optimization problem into a set of lower-dimensional problems~\cite{riener_exploiting_2013}.

\paragraph{(Term) Sparsity.} Complexity reduction via sparsity is a well-established technique in polynomial optimization. These methods can be divided into two main approaches, the first one based on few links between variables, called \emph{correlative sparsity}, and the second one based on few links between monomials, called \emph{term sparsity}. An overview of both methods can be found in~\cite{magron2023book}.

Here, we will focus on the latter and utilize that the support of the input polynomials is relatively small. A systematic way to exploit term sparsity in the moment-SOS hierarchy was introduced in a sequence of papers by Wang et al.~\cite{Wang2019termsparsity,Wang2019TSSOSAM,Wang2020ChordalTSSOSAM}. The idea is to create, at every step of the hierarchy, term sparsity graphs whose vertices are elements of monomial bases and whose edges should represent the sparsity pattern of the input polynomials. This has already found many applications~\cite{miller2026matrix,Handa2025framestructures,wang2021jsr, wang2022acopf}, and it can be combined with correlative sparsity~\cite{Wang2022CSTSSOSCA}.

The goal of this paper is to present a strategy for exploiting symmetry and sparsity simultaneously. More concretely, we will adapt the term sparsity hierarchy from~\cite{Wang2020ChordalTSSOSAM} to preserve the symmetries of the problem, such that we can exploit them after exploiting sparsity.

\paragraph{Main contributions.}
\begin{itemize}
\item \textbf{Structure of invariant chordal graphs.}
 We investigate the structure of chordal graphs invariant under a group $G$, show how their maximal cliques can be grouped into orbits, and how to identify the stabilizers of these cliques (Theorem~\ref{lem:two_chordal_orbits}). Moreover, we characterize chordality of invariant graphs by the existence of a \emph{perfect elimination ordering} of the vertex orbits with nonincreasing numbers of connected components (Corollary~\ref{cor:orbit_ordering}).
\item \textbf{Symmetric chordal extensions.}
Arbitrary chordal extensions typically break the symmetries of an invariant graph. We present an algorithm (Algorithm~\ref{alg:Symmetric_Chordal_Extension}) that preserves them by adding whole edge orbits and making whole vertex orbits simplicial. It terminates with an invariant chordal extension and a perfect elimination ordering on the level of the orbits (Theorem~\ref{thm:algorithm_correct}).
\item \textbf{Symmetry reduction for sparse relaxations.}
Theorem~\ref{lem:sym_reduction} shows how to exploit the symmetries of the PSD blocks corresponding to the maximal cliques of the term sparsity graphs in two ways: First, it is sufficient to restrict to one representative block for each orbit of the pairs of constraints and cliques. Second, each resulting block can be symmetry-reduced with respect to the subgroup stabilizing both the respective constraint and clique.
\item \textbf{Chordal stability for $S_n$.}
 For symmetric polynomials we prove that if each monomial in the graph involves at most $k^*$ variables, the corresponding $S_n$-invariant chordal graph remains chordal when extended to more variables once $n\geq2k^*+1$ (Theorem~\ref{thm:stability}). The same ordering of monomial orbits remains a perfect elimination ordering.
\item \textbf{Implementation.} We provide a Julia package \texttt{SymmetricTermSparsity.jl} implementing the algorithm for the fully symmetric case, i.e., where the objective and the constraints are invariant under the symmetric group $G = S_n$, and illustrate its performance on several benchmark instances. In this case the algorithm is essentially independent of the number of variables $n$.
\end{itemize}

\paragraph{Structure of this paper.}
The remainder of this section recalls moment-SOS relaxations and term sparsity. Afterwards, we investigate in Section~\ref{sec:chordal_graphs_and_automorphisms} the interplay between chordal graphs and their automorphism groups. Building on that, we propose an algorithm for exploiting term sparsity and symmetry in Section~\ref{sec:algorithm}, both for the unconstrained and the constrained case. We specialize this general framework to symmetric polynomials in Section~\ref{sec:S_n}. In Section~\ref{sec:comparison}, we compare our method to the recent approach in~\cite{klep2025exploitingtermsparsitysymmetryadapted} for exploiting both term sparsity and symmetries, in which first a symmetry adapted basis is computed and afterwards term sparsity is exploited with respect to this basis. Computational results are given in Section~\ref{sec:computational}.

\subsection{Polynomial Optimization and the Moment-SOS Hierarchy}

We consider polynomial optimization problems of the form
\begin{equation}\label{eqn:POP}
 f^*\coloneqq\inf_{x\in K}f(x),\qquad
 K\coloneqq\{x\in\R^n:g_j(x)\geq0,\ j=1,\ldots,m\},\tag{POP}
\end{equation}
where $f,g_1,\ldots,g_m\in\R[x] = \R[x_1, \dots, x_n]$.

A common approach to solve \eqref{eqn:POP} is the so-called \emph{moment-SOS hierarchy} introduced in \cite{Las01} and \cite{Parillo2000thesis}. The main idea is to relax \eqref{eqn:POP} to a sequence of \emph{semidefinite programming problems (SDPs)} of increasing size to get improving lower bounds on $f^*$.
For details on this approach one can consult \cite{Korda2020MomentSOS, Lasserre2009, Lasserre2015, Laurent2009}.

\paragraph{Notation and Definitions.} We will use the notation $\mathbb{S}_n$ for symmetric $n \times n$ matrices, $\mathbb{S}^+_n$ for $n \times n$ positive semidefinite (PSD) matrices and write as usual $X \succeq 0$ for $X \in \mathbb{S}^+_n$. We define $\N^n_t\coloneqq\{\alpha\in\N_0^n:|\alpha|\leq t\}$ and denote by $[x]_t$ the vector of monomials of degree at most~$t$.

We say that a polynomial $f \in \R[x]$ is a \emph{sum-of-squares (SOS)} if $f = \sum_{i = 1}^l q_i^2$ for polynomials $q_i \in \R[x]$. It holds that a polynomial $f$ of degree $d \coloneqq \deg(f)$ is SOS if and only if there exists a PSD matrix $Q \in \mathbb{S}^+_{\abs{\N^n_{d/2}}}$ such that $f = [x]_{d/2}^\top Q [x]_{d/2}$. Hence, asking for polynomials to be SOS can essentially be formulated as an SDP.

Let $\t{supp}(f)$ be the support of $f$, i.e., the monomials with nonzero coefficient in $f$. We further set $g_0\coloneqq1$, $d_0\coloneqq0$, $d_j\coloneqq\lceil\deg(g_j)/2\rceil$, and $t_{\min}\coloneqq\max\{\lceil\deg(f)/2\rceil,d_1,\ldots,d_m\}$.

We linearize a polynomial $f=\sum_{\alpha\in\N^n} f_\alpha x^\alpha\in\R[x]$ by replacing each monomial $x^\alpha$ with a variable $y_\alpha$ via the linear functional $L_y:\R[x]\to\R$ defined by
\[
    L_y(f)\coloneqq \sum_{\alpha\in\N^n} f_\alpha\, y_\alpha.
\]
This linearization gives rise to the \emph{(truncated) moment matrix} $M_t(y)\in \sym{|\N^n_t|}$ of order $t$, associated with the \emph{moment sequence} $y=(y_\alpha)_{\alpha\in\N^n}$, whose entries are defined by
\[
    (M_t(y))_{\alpha,\beta} \coloneqq L_y(x^{\alpha+\beta}) = y_{\alpha+\beta}, \qquad \text{for all } \alpha,\beta\in\N^n_t.
\]
Similarly, for a polynomial $g\in\R[x]$ we define the \emph{localizing matrix} $M_t(gy)\in \sym{|\N^n_t|}$ by
\[
    (M_t(gy))_{\alpha,\beta} \coloneqq L_y(g(x)\,x^{\alpha+\beta})
    = \sum_{\gamma\in\N^n} g_\gamma\, y_{\alpha+\beta+\gamma},
    \qquad \text{for all } \alpha,\beta\in\N^n_t.
\]
If we let linear functionals be applied entrywise to matrices, we find the more convenient forms
\begin{equation*}
    M_t(y) = L_y\left([x]_t[x]_t^\top\right) \quad \text{and}\quad M_t(gy) = L_y\left(g[x]_t[x]_t^\top\right),
\end{equation*}
where also the multiplication with $g$ is applied entrywise.

\paragraph{Moment-SOS Hierarchy.} At relaxation order $t\geq t_{\min}$, the moment relaxation is given by
\begin{equation}\label{eqn:moment}
 \begin{aligned}
 f_{\t{mom}}^{(t)}\coloneqq\inf_y\;&L_y(f)\\
 \text{s.t.}\;&y_0=1,\quad M_{t-d_j}(g_jy)\succeq0\quad(j=0,\ldots,m),
 \end{aligned}\tag{MOM$_t$}
\end{equation}
its sums-of-squares (SOS) dual is
\begin{equation*}
 \begin{aligned}
 f_{\t{sos}}^{(t)}\coloneqq\sup_\lambda\;&\lambda\\
 \text{s.t.}\;&f-\lambda=\sum_{j=0}^m g_j\sigma_j,\qquad
 \sigma_j\text{ SOS},\quad \deg(\sigma_j)\leq2(t-d_j),
 \end{aligned}
\end{equation*}
and it holds $f_{\t{sos}}^{(t)}\leq f_{\t{mom}}^{(t)}\leq f^*$.

Using Putinar's theorem \cite{Putinar1993}, it has been shown in \cite{Las01} that the sequences of optimal values $(f_{\t{sos}}^{(t)})_{t \geq t_\t{min}}$ and $(f_{\t{mom}}^{(t)})_{t \geq t_\t{min}}$ converge from below to $f^*$ if an \emph{Archimedean} assumption holds for the (untruncated) quadratic module $\mathcal Q(g_1,\ldots,g_m)\coloneqq\{\sigma_0+\sum_{j=1}^m g_j\sigma_j:\sigma_j\text{ SOS}\}$. This condition is for instance fulfilled if one can find $R \in \N$ such that $R - \sum_{i=1}^n x_i^2 \in \mathcal{Q}(g_1,\dots,g_m)$. For compact $K$, adding a redundant ball constraint makes the quadratic module Archimedean.

In the unconstrained case $K = \R^n$, we will assume that $\deg(f)$ is even and consider \eqref{eqn:moment} at level $t = \deg(f)/2$, because there cannot be cancellations for the leading term in an SOS representation for $f - \lambda$. In this case we will write $f_{\t{sos}} \coloneqq f_{\t{sos}}^{(t)}$ and $f_{\t{mom}} \coloneqq f_{\t{mom}}^{(t)}$.

\subsection{Term Sparsity}\label{sec:term_sparsity}

One major drawback of the moment-SOS hierarchy is that the size of the involved PSD matrices grows rapidly with the number of variables~$n$ and the relaxation order~$t$, namely proportional to~$\binom{n+t}{t}$. In practice this often means that high relaxation orders $t$ are not computationally tractable even for moderate~$n$.

We start by giving the main idea and results of \cite{Wang2019TSSOSAM,Wang2020ChordalTSSOSAM} on term sparsity. For a more detailed introduction we refer to these original papers and the book \cite{magron2023book} about sparse polynomial optimization.

The term sparsity approach is based on representing the \emph{term sparsity pattern} (TSP), that is, the supports of the polynomials \(f, g_1, \dots, g_m\) in~\eqref{eqn:POP}, by certain graphs.
\emph{Chordal extensions} of these graphs are then used to decompose the PSD matrices appearing in~\eqref{eqn:moment} according to their sparsity pattern into smaller PSD blocks.
Subsequently, additional edges can be added through the so-called \emph{support extension}, yielding a sequence of progressively finer approximations of the original problem~\eqref{eqn:moment}.

Recall that a graph is \emph{chordal} if every induced cycle has length three, and a \emph{chordal extension} adds edges to make a graph chordal. Suppose that entries of a symmetric matrix are specified on the diagonal and on the edges of a chordal graph $H$. The PSD completion theorem~\cite{Grone1984} states that these entries admit a positive semidefinite completion if and only if $X_K\succeq0$ for every maximal clique $K$ of $H$, where $X_K$ is the corresponding principal submatrix. For a more detailed introduction to chordal graphs and semidefinite programming we refer to~\cite{Vandenberghe2015}.

Fix $t\geq t_{\min}$ and set $V_j=[x]_{t-d_j}$. Define the initial support by
\begin{equation}\label{eq:init_supp}
 \mathcal A^{(0)}=\t{supp}(f)\cup\bigcup_{j=1}^m\t{supp}(g_j)\cup[x]_t^{\circ2},
\end{equation}
where $[x]_t^{\circ2}$ denotes all squares of monomials in $[x]_t$. For sparse orders $s\geq1$, we then perform two operations for each $j=0,\ldots,m$:
\begin{enumerate}
\item \textbf{Support extension.} Define the graph $F_{t,j}^{(s)}$ with nodes $V_j$ and edges
\begin{equation}\label{eq:support_extension}
 E(F_{t,j}^{(s)})=\{\{u,v\}:u\ne v,\ \exists w\in\t{supp}(g_j),\ uvw\in\mathcal A^{(s-1)}\}.
\end{equation}
\item \textbf{Chordal extension.} Choose a chordal extension $H_{t,j}^{(s)}$ of $F_{t,j}^{(s)}$ and update the support
\begin{equation}\label{eq:support_update}
 \mathcal A^{(s)}=\bigcup_{j=0}^m\{uvw:\ u=v\text{ or }\{u,v\}\in E(H_{t,j}^{(s)}),\ w\in\t{supp}(g_j)\},
\end{equation}
where $u,v\in V_j$.
\end{enumerate}
Writing $\mathcal K_{s,t,j}$ for the maximal cliques of $H_{t,j}^{(s)}$, this gives the two-level hierarchy
\begin{equation}\label{eqn:tssos_constrained}
 \begin{aligned}
 f_{\t{tsp}}^{(s,t)}\coloneqq \inf_y\;&L_y(f)\\
 \text{s.t.}\;&y_0=1, \\&M_{t-d_j}(g_jy)_K\succeq0, \quad j=0,\ldots,m,\ K\in\mathcal K_{s,t,j}.
 \end{aligned}\tag{TSP$_{s,t}$}
\end{equation}
At fixed $t$, the graphs are nested in $s$, hence
\[
 f_{\t{tsp}}^{(s,t)}\leq f_{\t{tsp}}^{(s+1,t)}\leq f_{\t{mom}}^{(t)}\leq f^*,
\]
and the graph sequence stabilizes after finitely many steps.

If the \emph{maximal chordal extension} is used, which completes every connected component, the stabilized bound equals the dense moment bound~\cite{Wang2019TSSOSAM}. Smaller chordal extensions may yield smaller SDP blocks but in general are not guaranteed to recover this bound.

Despite lacking convergence guarantees, in practice one is still often interested in small chordal extensions (low number of added edges) to keep the sizes of the maximal cliques and hence the SDPs rather small. However, computing the \emph{smallest chordal extension} of a graph, i.e., the one that minimizes added edges, is NP-hard \cite{Yannakakis1981fillin}. Fortunately, there exist several heuristics to compute an approximately smallest chordal extension, see for instance \cite{BODLAENDER2010259,Heggernes2006}. In Section~\ref{sec:sym_chordal_extension}, we will introduce \emph{symmetric chordal extensions} that preserve the automorphisms of the TSP graphs and therefore allow to fully exploit symmetries in addition to term sparsity.

\section{Chordal Graphs and their Automorphism Groups}\label{sec:chordal_graphs_and_automorphisms}

In this section, we study the connections between the structure of a finite chordal graph $H=(V,E)$ and a subgroup of its \emph{automorphism group} $G\leq\aut H$, i.e., the group of all permutations of \(V\) that preserve adjacency. This allows us to develop an algorithm for symmetric chordal extensions as well as for determining the symmetries of the resulting maximal cliques in Section~\ref{sec:algorithm}. As the elementary proofs of these results are not crucial for understanding, we refer the interested reader to Appendix~\ref{app:graphs}.

Write $N(v)$ and $N[v] \coloneqq N(v) \cup \{v\}$ for the \emph{open} and \emph{closed neighborhood} of $v$ and $H[W]$ for the subgraph induced by $W\subseteq V$. Among the many equivalent characterizations of chordal graphs, we will use one based on the existence of a \emph{perfect elimination ordering (PEO)}. Recall that a vertex $v \in V$ of $H$ is \emph{simplicial} if its neighborhood $N(v)$ is a clique. A subset $W \subseteq V$ of vertices is \emph{simplicial} if every vertex in $W$ is simplicial.

Every nonempty chordal graph has a simplicial vertex~\cite{Dirac1961}. We can remove a simplicial vertex $v$ from a chordal graph $H$ and consider the induced subgraph $H[V\setminus \{v\}]$. As every induced subgraph of a chordal graph is again chordal, we can find a simplicial vertex in $H[V\setminus \{v\}]$ as well. Continuing this process gives a \emph{perfect elimination ordering}: each vertex is simplicial in the graph induced by itself and the remaining vertices. Conversely, a graph admitting a PEO is chordal~\cite{Fulkerson1965}. At each step, the closed neighborhood of the eliminated vertex in the remaining graph is a clique in $H$, and there are at most $\abs{V}$ many maximal cliques in $H$. Fortunately, testing chordality and finding a PEO can be done in linear time~\cite{Gavril1972,Tarjan1984}.

For $v\in V$, its \emph{orbit} (or \emph{$G$-orbit}) is $\O v=\{\sigma(v):\sigma\in G\}$\footnote{Sometimes we also write $O_G(v)$ to highlight the group $G$.}. Similarly, $\O{uv}$ denotes an orbit of an edge\footnote{We will denote edges either by $\{u, v\} \in E$ or shortly just by $uv \in E$ for $u, v \in V$.}.
It holds that the vertex set $V$ decomposes into disjoint orbits $V = \O{v_1} \sqcup \dots \sqcup \O{v_l}$ for suitable representatives $v_1, \dots, v_l \in V$, and, since automorphisms preserve simpliciality, a simplicial vertex belongs to a simplicial orbit. An \emph{orbit PEO} eliminates whole orbits, each simplicial in the remaining graph.

We say that $G$ \emph{acts transitively} on a set $V$ if for any
$u,v\in V$ there exists $\sigma\in G$ with $\sigma(u)=v$.
A graph is \emph{vertex-transitive with respect to $G$} if $G$ acts
transitively on its vertex set. In particular, each induced subgraph $H[O_G(v)]$ is vertex-transitive with respect to $G$.

The action of $G$ on $V$ extends to the power set $2^V$ via
$\sigma(W)\coloneqq\{\sigma(w)\mid w\in W\}$ for $W \subseteq V$. Thus, $G$ acts transitively on a family $\mathcal V\subseteq 2^V$
if and only if $\mathcal V$ forms a single orbit under this action.

For any action of $G$ on a set $X$, we denote the
\emph{stabilizer} of $a\in X$ by
$\stab{G}{a}\coloneqq\{\sigma\in G\mid\sigma(a)=a\}$.
We will use this notation in particular for vertex subsets $W\subseteq V$
and polynomials $f\in\R[x]$ under their respective group actions.

The structure of invariant chordal graphs is now particularly simple on a single vertex orbit.

\begin{lemma} \label{lem:single_chordal_orbit}
    Consider $H[\O{v}]$ with $v \in V$. Then $H[\O{v}]$ is chordal if and only if it consists of disjoint, equally sized cliques $H[C_1]$, \dots, $H[C_m]$ for some $m \in \N$. Furthermore, $G$ acts transitively on $\mathcal{C} \coloneqq \{C_1, \dots, C_m\}$.
\end{lemma}

\begin{corollary}  \label{cor:single_chordal_orbit}
    Let $H$ be a vertex-transitive graph. If $H$ is chordal and connected, then $H$ is complete.
\end{corollary}

For every $i$, let $C^{(i)}_1,\ldots,C^{(i)}_{r_i}$ be the connected components of $H[\O{v_i}]$, where $r_i$ is the number of connected components of $H[\O{v_i}]$. We call two vertex orbits neighbors if there is an edge orbit between them. The following theorem describes the maximal cliques generated by a simplicial orbit and their stabilizers.

\begin{theorem} \label{lem:two_chordal_orbits}
    Let $H = (V, E)$ be chordal and let $\O{v_1}$ be simplicial. Let $H[\O{v_2}], \dots,\allowbreak H[\O{v_{t}}]$ be the neighbors of $H[\O{v_1}]$. Then, for all $j \in [r_1]$, $i \in \{2, \dots, t\}$,
    \begin{enumerate}[label=\alph*)]
        \item the maximal cliques generated by $\O{v_1}$ have equal size and are given by $K^{(1)}_j \coloneqq N[u_j] = C^{(1)}_j \cup N(u_j)$, for any $u_j \in C^{(1)}_j$,
        \item there is a permutation $\tau$ of $\{2, \dots, t\}$ such that
        \[
        r_{\tau(2)} \mid r_{\tau(3)} \mid\cdots\mid r_{\tau(t)} \mid r_1,
        \]
        \item $G$ acts transitively on $\{K^{(1)}_1, \dots, K^{(1)}_{r_1}\}$,
        \item $\stab{G}{K^{(1)}_j} = \stab{G}{C^{(1)}_j}$, and in particular $\stab{G}{K^{(1)}_1} = G$ if and only if $H[\O{v_1}]$ is connected.
    \end{enumerate}
\end{theorem}

Thus all maximal cliques generated at one elimination step have the same size and belong to one orbit, although an individual clique may be invariant only under a proper subgroup of~$G$. Moreover, a simplicial orbit with a maximum number of connected components always exists (see Lemma~\ref{lem:max_connected_components}). Repeating this observation gives the following characterization.

\begin{corollary} \label{cor:orbit_ordering}
    Let $H = (V, E)$ be a graph with $\O{v_1} \sqcup \dots \sqcup \O{v_l} = V$. $H$ is chordal if and only if there exists~$\tau \in S_l$ such that the ordering $\O{v_{\tau(1)}}$, \dots, $\O{v_{\tau(l)}}$ is a PEO and $r_{\tau(1)} \geq r_{\tau(2)} \geq \dots \geq r_{\tau(l)}$.
\end{corollary}

\section{An Algorithm for Sparse \texorpdfstring{$G$}{G}-invariant Polynomial Optimization}\label{sec:algorithm}

Using the results from Section \ref{sec:chordal_graphs_and_automorphisms}, we can now formulate an algorithm that exploits both term sparsity and symmetry for solving $G$-invariant polynomial optimization problems. Throughout this section, $G$ is a finite group acting by permutations of the variables. For simplicity, we start with the unconstrained case $K = \RR^n$ and a $G$-invariant polynomial $f \in \R[x]^G$, i.e., $\sigma(f) = f$ for all $\sigma \in G$, and later extend the approach to the constrained case in Section~\ref{sec:constrained_case}. Set $F^{\t{tsp}} \coloneqq F^{(1)}_{\deg(f)/2, 0}$ for the initial term sparsity graph. If $f \in \R[x]^G$, then, by construction, $F^{\t{tsp}}$ is also \emph{$G$-invariant}, i.e., $\sigma(F^{\t{tsp}}) = F^{\t{tsp}}$ for all $\sigma \in G$, where $\sigma(F^{\t{tsp}})\coloneqq\bigl(\sigma(V),\sigma(E)\bigr)$ and
\begin{equation} \label{eq:vertices_edges_action}
    \sigma(V)\coloneqq\{\sigma(m)\mid m\in V\},
    \qquad
    \sigma(E)\coloneqq
    \bigl\{\{\sigma(m),\sigma(m')\}\mid \{m,m'\}\in E\bigr\}.
\end{equation}

The main idea of the algorithm is very simple: We use the term sparsity approach, as reviewed in Section \ref{sec:term_sparsity}, but instead of adding single edges to the term sparsity graph in each iteration, we add whole edge orbits. This ensures that the resulting graphs remain $G$-invariant, and we can exploit the symmetries in the corresponding moment-SOS relaxations.

In general, if a polynomial $f$ is $G$-invariant, we can always represent $F^{\t{tsp}}$ as an \emph{orbit graph}, whose vertices are the monomial orbits and whose edges are the edge orbits. Working in this graph, i.e., adding whole edge orbits in each iteration, ensures that all intermediate graphs, generated by chordal and support extensions in the term sparsity hierarchy, remain $G$-invariant.

\subsection{Symmetric Chordal Extension}\label{sec:sym_chordal_extension}

We call a chordal extension \emph{symmetric} if it preserves the prescribed group $G$. Of course, one can use the maximal chordal extension, which preserves the symmetries of the TSP graph automatically, but often results in dense SDPs. That is why we are especially interested in \emph{small} symmetric chordal extensions, i.e., chordal extensions that keep the sizes of the maximal cliques small.

We construct a PEO on the level of monomial orbits. Depending on the strategy (see Remark \ref{rem:simplicial}), we choose in each step of the ordering an orbit to be made simplicial by adding appropriate edge orbits. After removing it from the graph, we continue with the remaining graph until all orbits are removed. The resulting ordering of orbits then gives a symmetric chordal extension of the original graph, see Algorithm \ref{alg:Symmetric_Chordal_Extension}.

By Lemma \ref{lem:single_chordal_orbit}, an induced subgraph $F^{\t{tsp}}[O(m_i)]$ is chordal if and only if all its connected components are complete. Therefore, to make $F^{\t{tsp}}[O(m_i)]$ chordal, we just have to add all missing edges in each connected component. This step adds whole edge orbits. To make a selected orbit simplicial, we then add the edge orbits joining its nonadjacent neighbors, repeating until its neighborhood is a clique.

\begin{algorithm}{Symmetric Chordal Extension}\label{alg:Symmetric_Chordal_Extension}
\textbf{Input:} Finite, $G$-invariant graph $F=(V,E)$ with vertex orbits $O(m_1),\ldots,O(m_l)$.\\
\textbf{Output:} $G$-invariant chordal extension $H$ of $F$ and an orbit PEO.
\begin{enumerate}[label=\arabic*.,leftmargin=7mm]
\item Set $H=F$, $U=V$, and start with an empty ordering.
\item While $U\ne\varnothing$:
\begin{enumerate}[label=(\alph*),leftmargin=7mm]
\item Complete every connected component of each $H[O(m_i)]$ with $O(m_i)\subseteq U$.\label{line1.4}
\item Choose one of the remaining orbits $W=O(m_z)$, depending on the chosen strategy.\label{line1.6}
\item In $H[U]$, repeatedly add the whole $G$-orbit of each missing edge $uv$ for which $u,v$ are distinct neighbors of some $w\in W$, until no such edge is missing.\label{line1.7}
\item Append $W$ to the ordering and set $U\leftarrow U\setminus W$.
\end{enumerate}
\item Return $H$ and its orbit PEO.
\end{enumerate}
\end{algorithm}

\begin{theorem}\label{thm:algorithm_correct}
Algorithm~\ref{alg:Symmetric_Chordal_Extension} is correct and terminates after $l$ orbit eliminations.
\end{theorem}
\begin{proof}
Every added edge belongs to a whole edge orbit, so invariance is preserved. As $F$ is finite, making a chosen orbit simplicial terminates after adding enough edges, and the whole orbit can be eliminated.  After $l$ steps, the orbit ordering expands to a vertex PEO of $H$, which proves chordality.
\end{proof}

\begin{remark}\label{rem:simplicial}
The orbit choice in Line~2\ref{line1.6} influences the balance between sparsity and symmetry. Choosing an orbit with many components promotes sparsity, but may produce cliques with proper stabilizer subgroups. Choosing a complete orbit produces a clique invariant under all of $G$, often at the cost of more added edges. To enforce the latter strategy, a selected orbit can first be completed to a single clique. Of course, other classical heuristics for obtaining small chordal extensions can be adapted to the level of orbits, like for instance the minimum-degree heuristic (see~\cite{Heggernes2006} for a survey on minimal chordal extensions). We will compare some of these approaches and their computational implications later in Section~\ref{sec:computational}.
\end{remark}

For details on computational aspects of Algorithm~\ref{alg:Symmetric_Chordal_Extension} we refer to Appendix~\ref{app:implementation}. In particular, it is shown how to add missing edge orbits in Line~2\ref{line1.7} directly by combining already present edge orbits in $H$. Moreover, using Theorem~\ref{lem:two_chordal_orbits}, one can determine the maximal cliques of $H$ needed in the relaxations~\eqref{eqn:tssos_constrained} as well as their respective symmetry group.

\subsection{Support Extension}

The general idea of adding edge orbits instead of single edges is reflected in a straightforward way in the support extension step of the term sparsity hierarchy. In the unconstrained case, with indices $j,t$ omitted, we set

\begin{equation}\label{eq:support_extension_orbit}
 E(F^{(s)})=\bigcup_{uv\in\mathcal A^{(s-1)},\ u\ne v}\O{\{u,v\}},
\end{equation}
where $u,v$ range over the monomial basis $[x]_t$. This is simply~\eqref{eq:support_extension} expressed in terms of edge orbits, i.e., every support extension step preserves the symmetries of the term sparsity graph automatically.

\subsection{The Constrained Case}\label{sec:constrained_case}

Now we show how to extend the approach to constrained polynomial optimization. We will look at the following cases of $G$-invariant POPs:
\begin{itemize}
    \item $f \in \R[x]^G$ and $g_j \in \R[x]^G$, for all $j \in [m]$, i.e., all the constraints are $G$-invariant,
    \item $f \in \R[x]^G$ and $\{g_1, \dots, g_m\} = \{\sigma (g_1), \dots, \sigma (g_m)\}$ for all $\sigma \in G$, i.e., just the set of constraints $\{g_1, \dots, g_m\}$ is $G$-invariant.
\end{itemize}

\paragraph{All Constraints $G$-invariant.} In this case, not only the initial TSP graph $F^{\t{tsp}}$ of $f$ is $G$-invariant, but also all initial graphs $F^{(1)}_{t,j}$ corresponding to the constraints $g_j$, $j \in [m]$, are $G$-invariant. Hence, we simply apply symmetric, i.e., $G$-preserving, chordal extensions to each of these graphs. Furthermore, as in the unconstrained case, every support extension will preserve the $G$-invariance of these graphs. Therefore, at every relaxation order $t$ and sparse order $s$ we have that the SDPs \eqref{eqn:tssos_constrained} are $G$-invariant, and we can fully exploit this symmetry, as we will see in Section~\ref{sec:symmetry_reduction}.

As an example, consider a $G$-invariant polynomial $f \in \R[x]^G$ over the unit ball $B_1(0)$. If $G \leq S_n$, then the graphs $F_{t,j}^{(s)}$ appearing in the term-sparsity algorithm are all $G$-invariant.

\paragraph{$G$-invariant Set of Constraints.} The condition $\{g_1, \dots, g_m\} = \{\sigma (g_1), \dots, \sigma (g_m)\}$ implies that the constraints split into $G$-orbits $\{g_1, \dots, g_m\} = \O{g_1} \cup \dots \cup \O{g_{\Tilde{m}}}$ for some $\Tilde{m} \leq m$. For notational simplicity we assume that there is just one orbit of constraints $\O{g_1}$, the extension to more orbits is straightforward. Hence, the action of $G$ on $\{g_1, \dots, g_m\} = \O{g_1}$ is transitive: For every $i, j \in [m]$ we can find $\sigma \in G$ with $\sigma(g_i) = g_j$. By definition, every $g_i$ is invariant under $G_i \coloneqq \stab{G}{g_i}$ and this invariance translates directly to the initial TSP graph $F_{t, i}^{(1)}$ of $g_i$, because the initial support $\mathcal{A}^{(0)}$ is $G$-invariant. Moreover, the property $\sigma(g_i) = g_j$ for some $\sigma \in G$ implies $\sigma(F_{t, i}^{(1)}) = F_{t, j}^{(1)}$.

For the following chordal extensions we have to be careful. To ensure $\sigma(H_{t, i}^{(1)}) = H_{t, j}^{(1)}$
for all $i, j \in [m]$, we perform, up to $G$-symmetry, the same chordal extension on~$F_{t, i}^{(1)}$ and~$F_{t, j}^{(1)}$. More formally, whenever we add an edge orbit $O_{G_i}(e)$ to $F_{t, i}^{(1)}$, we correspondingly add the $G_j$-orbit $\sigma(O_{G_i}(e))$ to $F_{t, j}^{(1)}$. Doing this for each sparse order $s$ guarantees that we always have one $G$-orbit of TSP graphs for the constraints $g_1, \dots, g_m$. Additionally, the support $\mathcal{A}^{(s)}$ remains $G$-invariant at every step and hence the TSP graph for $j = 0$ is always invariant under the whole symmetry group $G$. We will show how to exploit these symmetries in Theorem~\ref{lem:sym_reduction}.

As an example, consider the problem of minimizing a $G$-invariant polynomial $f \in \R[x]^G$ over the nonnegative orthant $\R_{\geq 0}^n$, where $G \leq S_n$ is some subgroup of the symmetric group. While the problem itself is $G$-invariant, each individual constraint is only invariant under a subgroup $\stab{G}{x_i} \leq G$. If $G = S_n$, $\stab{G}{x_i} \cong S_{n-1}$ and the constraints form one $S_n$-orbit of constraints.

\subsection{Symmetry Reduction}
\label{sec:symmetry_reduction}\label{sec:symmetries}

Here, we show how to obtain symmetry-reduced versions of the
relaxations~\eqref{eqn:tssos_constrained} in the general case where
$G$ (potentially) permutes the constraint polynomials.
Throughout, $G$ is finite and acts by permutations of the variables.

We write $\sigma j$
for the index satisfying $g_{\sigma j}=\sigma(g_j)$ for $j\geq1$, and $\sigma0\coloneqq0$.

For fixed relaxation order $t$ and sparse order $s$, we assume the invariance condition
\begin{equation} \label{eq:chordal_compatibility}
H_{t,\sigma j}^{(s)}=\sigma(H_{t,j}^{(s)}),
\qquad
\text{ for all }\sigma\in G,
\end{equation}
for the chordal TSP graphs $H_{t,0}^{(s)}, \dots, H_{t,m}^{(s)}$. Under this condition,
$G$ acts on
\[
    \mathcal I
    :=\{(j,K):j=0,\ldots,m,\ K\in\mathcal K_{s,t,j}\}
\]
by $\sigma(j,K)\coloneqq(\sigma j,\sigma K)$, and we denote the stabilizer of a clique $K$ in $G_j = \stab{G}{g_j}$ by
\[
    G_{j,K}
    :=\{\sigma\in G:\sigma(g_j)=g_j,\ \sigma(K)=K\}
    =G_j\cap\stab G K.
\]
The basic idea is to retain one representative of each constraint-clique orbit
and block-diagonalize its matrix under $G_{j,K}$.

We write $y^G$ for an invariant moment sequence, represented by one
variable per monomial orbit, and $L^G_{y^G}$ for its associated
linear functional (see Appendix~\ref{app:symmetry} for the necessary background).

\begin{theorem}\label{lem:sym_reduction}
Suppose that $f$ is $G$-invariant, the set
$\{g_1,\ldots,g_m\}$ is $G$-invariant, and the chordal TSP graphs
satisfy~\eqref{eq:chordal_compatibility} for $j=0,\ldots,m$.
Let $\mathcal P$ contain one representative of each $G$-orbit in
$\mathcal I$.
For invariant moments, denote by
$M_{t-d_j}^{G_{j,K}}(g_jy^G)_K$ the block-diagonalized form of
$M_{t-d_j}(g_jy^G)_K$ with respect to $G_{j,K}$.
Then~\eqref{eqn:tssos_constrained} has the same feasible objective
values as
\begin{equation}\label{eqn:sym_tssos_constrained}
 \begin{aligned}
 f_{G\text{-}\t{tsp}}^{(s,t)}
   \coloneqq \inf_{y^G}\;&L^G_{y^G}(f)\\
 \text{s.t.}\;&y^G_0=1,\\
 &M_{t-d_j}^{G_{j,K}}(g_jy^G)_K\succeq0,
       \qquad (j,K)\in\mathcal P.
 \end{aligned}
 \tag{$G$-TSP$_{s,t}$}
\end{equation}
\end{theorem}

\begin{proof}
By Lemma~\ref{lem:moment_permutation} we have
\begin{equation}\label{eq:permutation_congruence}
 M_{t-d_{\sigma j}}(g_{\sigma j}\,\sigma(y))_{\sigma K}
 =
 P_{\sigma,K}\,
 M_{t-d_j}(g_jy)_K\,
 P_{\sigma,K}^{\top},
\end{equation}
where $P_{\sigma,K}$ is the permutation matrix induced by the
bijection $K\to\sigma K$, $u\mapsto\sigma(u)$.
The invariance condition~\eqref{eq:chordal_compatibility} ensures that $(\sigma j,\sigma K)$
belongs to $\mathcal I$ whenever $(j,K)$ does.
Consequently, $\sigma(y)$ is feasible whenever $y$ is feasible.
As in the proof of Theorem~\ref{thm:folklore}, the Reynolds average
$\bar y=\reynolds{G}{y}$ is therefore feasible and satisfies
$L_{\bar y}(f)=L_y(f)$.
Hence, we may restrict to invariant moment sequences.

For invariant moments,~\eqref{eq:permutation_congruence} shows that matrices
indexed by pairs in the same $G$-orbit are permutation-congruent.
It therefore suffices to impose one PSD constraint per pair
orbit.
Moreover, for $\sigma\in G_{j,K}$, the same identity implies that
$M_{t-d_j}(g_jy^G)_K$ commutes with $P_{\sigma,K}$.
Thus, by writing this matrix in a symmetry-adapted basis, we can block-diagonalize $M_{t-d_j}(g_jy^G)_K$ without changing the feasible objective values, as reviewed in Appendix~\ref{app:symmetry}.
\end{proof}

In the unconstrained case this reduces to
one representative $K$ of each clique orbit and block-diagonalization
under $\stab G K$.
We note that a related structural decomposition has been observed in the
context of symmetries in AM/GM-based optimization
\cite[Theorem~3.1]{Mostrou2022AMGM}.

\subsection{Example}\label{sec:running_example}

We illustrate the techniques with a simple example in the unconstrained case. Consider the polynomial
\begin{equation*}
 f=\sum_{i=1}^4x_i^4+\sum_{i=1}^4x_ix_{i+1}x_{i+2}^2
   +\sum_{i=1}^4x_ix_{i+1}+x_1x_2x_3x_4,
\end{equation*}
in $n = 4$ variables, which is invariant under the action of the cyclic group $\mathbb{Z}_4 = \langle (1~2~3~4) \rangle$ acting on the variables by permuting their indices (the indices in the sums are taken mod~4, i.e., $x_5 = x_1$ etc.).

\begin{figure}[htbp]
 \centering\includegraphics[width=\linewidth]{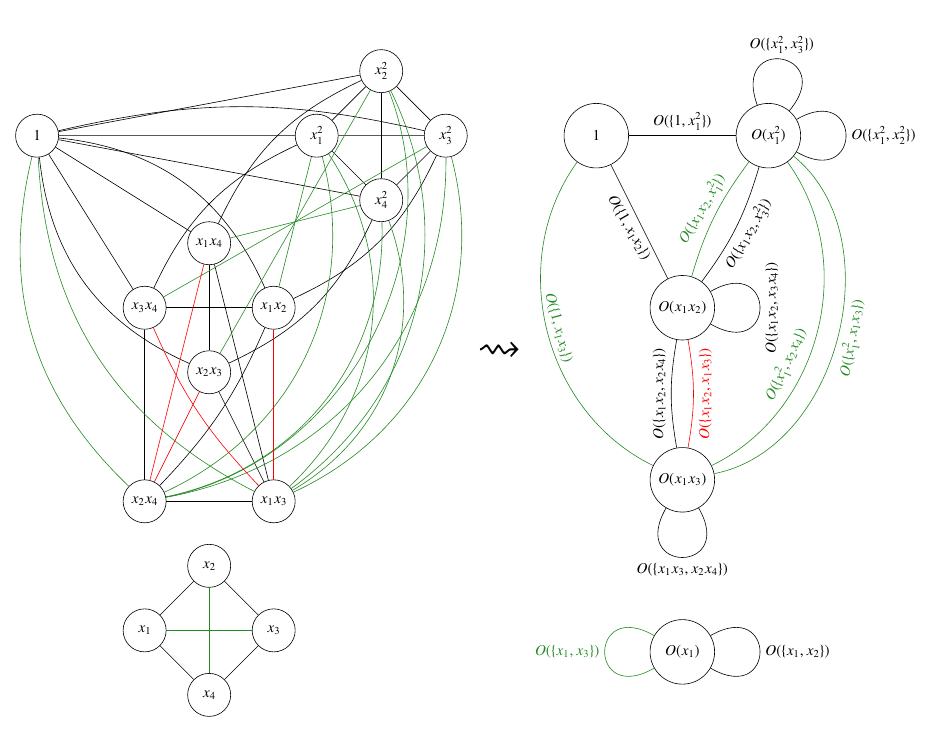}
 \caption{Term sparsity graph for the example (left) and illustration as orbit graph (right) with symmetric chordal extension (\textcolor{ForestGreen}{green}) and support extension (\textcolor{red}{red}).}
 \label{fig:Running_ex}
\end{figure}

We use the standard monomial basis $[x_1,x_2,x_3,x_4]_2$. The initial TSP graph $F^{\t{tsp}}$ of $f$ is shown in Figure \ref{fig:Running_ex} (left). As $f$ is $\mathbb{Z}_4$-invariant, the TSP graph $F^{\t{tsp}}$ is invariant under the action of $\mathbb{Z}_4$, acting on the monomial vertices. Hence, we can group the vertices and edges of $F^{\t{tsp}}$ into orbits, as shown in Figure \ref{fig:Running_ex} (right).

\paragraph{Chordal extension and cliques.}
First, we complete the induced subgraphs of individual orbits. Only $\O{x_1}$ requires the additional edge orbit $\O{\{x_1,x_3\}}$. The orbit $\O{x_1x_2}$ has two components, whereas the other orbits are connected, so the component-count, i.e., sparsity-promoting, strategy selects $\O{x_1x_2}$ first. Making it simplicial and repeating this procedure gives the orbit PEO
\[
 \O{x_1x_2},\quad\O{x_1},\quad\O1,\quad\O{x_1^2},\quad\O{x_1x_3}.
\]
The maximal cliques are $K^{(1)}$, its image under the permutation $(1\ 2\ 3\ 4)$, and $K^{(2)},K^{(3)}$, where
\begin{align*}
 K^{(1)}&=\{x_1x_2,x_3x_4,1,x_1^2,x_3^2,x_2x_4\},\\
 K^{(2)}&=\{x_1,x_2,x_3,x_4\},\\
 K^{(3)}&=\{1,x_1^2,x_2^2,x_3^2,x_4^2,x_1x_3,x_2x_4\}.
\end{align*}
Thus $K^{(1)}$ has stabilizer $\langle(1\ 3)(2\ 4)\rangle\cong S_2$, while $K^{(2)}$ and $K^{(3)}$ are invariant under $\mathbb{Z}_4$.

\paragraph{Symmetry reduction.}
Theorem~\ref{lem:sym_reduction} allows us to retain only one of the two copies of $K^{(1)}$. Its $6\times6$ matrix splits into blocks of sizes $4$ and $2$. The $\mathbb{Z}_4$-invariant blocks for $K^{(2)}$ and $K^{(3)}$ split into real isotypic blocks of sizes $(1,1,2)$ and $(3,2,2)$, respectively. In both cases the last $2\times2$ block, corresponding to the rotation representation, is a scalar multiple of the identity and can be replaced by one scalar inequality. The resulting PSD block sizes are therefore
\[
 4_13_12_21_4,
\]
where subscripts denote multiplicities (see Appendix~\ref{app:running_bases} for the corresponding symmetry-adapted basis). In this case, using only $\mathbb{Z}_4$-symmetry gives real PSD block sizes $6_1 5_1 4_1$.

\paragraph{Support extension.}
After the next support extension and chordal extension, the graph consists of two complete components: all even-degree monomials in $[x]_2$, and all odd-degree monomials. The graph stabilizes at this point. This decomposition corresponds to the sign symmetry $(x_1, x_2, x_3, x_4) \mapsto (-x_1, -x_2, -x_3, -x_4)$ (see~\cite[Theorem 6.5]{Wang2019TSSOSAM}) and together with the $\mathbb{Z}_4$ symmetry this gives real block sizes $4_2 3_1 1_3$.

\section{Optimizing with Sparse \texorpdfstring{$S_n$}{Sn}-invariant Polynomials}\label{sec:S_n}

In this section, we specialize the previously developed methods to the case of optimizing symmetric polynomials with symmetric constraints, i.e., polynomials that are invariant under the standard action of the symmetric group $S_n$ on the variables.

Symmetric formulations have been investigated intensively in the literature (see e.g. \cite{riener2016symmetric,BlekhermanRiener2021, KurpiszLeppanenMastrolilli2020,Raymond2016Hypercube,riener_exploiting_2013,Heaton2021counterexample}) and they appear in many applications such as extremal combinatorics. Moreover, the symmetric group is well-studied, and its representation theory is well-understood (see e.g. \cite{Sagan2001symmetricgroup, serre1977representations,FultonHarris1999,James1984reptheory}).

Here, we will look at the following type of \emph{stability} for the standard action of $S_n$: We will show that blowing up an $S_n$-invariant graph to an $S_{n+1}$-invariant graph does not destroy chordality once $n$ is large enough (Theorem~\ref{thm:stability}). This implies that Algorithm~\ref{alg:Symmetric_Chordal_Extension} stabilizes in the sense that the same edge orbits are added for $n$ and $n+1$ as soon as $n$ is large enough and a monomial orbit order for the PEO is fixed.

\subsection{Chordal Stability}

The motivation for this subsection is the observation that, for
symmetric polynomials of fixed degree, the number and sizes of the
blocks in the symmetry-reduced SOS formulation \emph{stabilize}
once the number of variables is sufficiently large
\cite[Theorem~4.7]{riener_exploiting_2013}.
Recently, this result has been generalized to other classical Weyl
groups \cite[Theorem~1.12]{levin2025dimensionfreedescriptionsconvexsets}
(see also \cite{Raymond2016Hypercube,Debus2023reflection}).

Here we discuss a similar phenomenon for $S_n$-invariant graphs, whose vertices are monomials,
namely whether chordality is preserved when the number of variables
is increased. To this end, let $H_n=(V_n,E_n)$ be an $S_n$-invariant
graph whose vertices are monomials in~$n$ variables.
For $N\geq n$, we identify these monomials with monomials in~$N$
variables by padding their exponent vectors with zeros, and regard
$S_n$ as the subgroup of $S_N$ fixing the additional variables.
We define the extended graph by
\[
    H_N=(V_N,E_N):=(S_NV_n,S_NE_n),
\]
where $S_N$ acts on monomials and on pairs of monomials as in~\eqref{eq:vertices_edges_action}.
We write $O_n(m)=S_nm$ for the orbit of the monomial $m$ in $n$ variables.

The \emph{length} of a monomial $m=x^\alpha$ is the number of nonzero
entries of $\alpha$. We denote the maximum length of the monomials
in $V_n$ by $k^*$.

\begin{theorem}\label{thm:stability}
Let $H_n=(V_n,E_n)$ be an $S_n$-invariant chordal graph, whose vertices are monomials of maximum length $k^*$, and assume $n\geq 2k^* + 1$.
Then $H_N$ is chordal for every $N\geq n$.
Moreover, every orbit PEO of $H_n$ induces an orbit PEO of $H_N$.
\end{theorem}

\begin{figure}[tbp]
    \centering
    \includegraphics{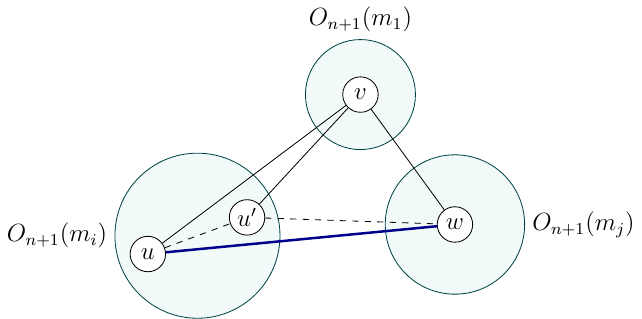}
    \caption{Proof of Theorem~\ref{thm:stability}: The dashed edges are added due to the simpliciality of $v$, the \textcolor{blue!55!black}{blue} edge because $u'$ is simplicial in the relabeled copy of the subgraph induced by $O_{n}(m_i) \cup O_{n}(m_j)$.}
    \label{fig:stab_thm}
\end{figure}

\begin{proof}
By induction, it suffices to show the statement for $N = n+1$. Let $O_n(m_1),\ldots,O_n(m_l)$ be an orbit PEO of $H_n$, and choose
$v\in O_n(m_1)$. Take distinct $u,w\in N_{H_{n+1}}(v)$ with $u \in O_{n+1}(m_i), w \in O_{n+1}(m_j)$ and $i \leq j$.

If $u,v,w$ together use at most $n$ indices, simpliciality
of $v$ gives $\{u,w\}\in E_{n+1}$, as $H_{n+1}[V_n]=H_n$.

It remains to consider the case where the monomials $u,v,w$ together use all $n+1$ indices. Any two of them use at most $2k^*\le n-1$, so each monomial has at least two indices occurring in neither of the others. Choose one such index $a$ of $u$ and one such index $b$ of $w$. Set $\sigma=(a\,b)$ and $u'=\sigma(u)$. Since $\sigma$ fixes $v$, we
have $\sigma(\{v,u\}) = \{v, u'\} \in E_{n+1}$. Also $u'\ne w$, since $u'$ retains a second index exclusive to $u$.

The triple \(v,u,u'\) now uses at most \(2k^*+1\le n\) indices. The triple \(v,u',w\) omits \(a\), so it also uses at most \(n\) indices. Thus each of these triples lies in a (relabeled) copy of $H_n$, and, as $v$ is simplicial in $H_n$, we get $\{u,u'\},\{u',w\}\in E_{n+1}$.

Finally, also the triple $u,u',w$ with at most $2k^* \leq n$ indices lies in a copy of $H_n$. As $u, u' \in O_{n+1}(m_i), w \in O_{n+1}(m_j)$ and $i \leq j$, we can apply simpliciality of $u'$ in a copy of the induced subgraph of $O_n(m_i) \cup O_n(m_j)$ in $H_n$ and obtain $\{u,w\}\in E_{n+1}$ (see Figure~\ref{fig:stab_thm} for an illustration).

Thus $v$ is simplicial in $H_{n+1}$, and, as $S_{n+1}$ acts transitively on $O_{n+1}(m_1)$, the whole orbit $O_{n+1}(m_1)$ is simplicial. Removing this orbit and repeating the argument on the
remaining induced graphs gives the orbit PEO
$O_{n+1}(m_1),\ldots,O_{n+1}(m_l)$ of $H_{n+1}$.
\end{proof}

In particular, Theorem~\ref{thm:stability} implies that Algorithm~\ref{alg:Symmetric_Chordal_Extension} creates the same output edge orbits for $N \geq n$ variables whenever a PEO is fixed and $n \geq 2k^*+1$.

\begin{remark}
    Theorem~\ref{thm:stability} generalizes to other permutation actions of $S_n$ in a straightforward manner. As an example, consider variables with two indices $x_{i,j}$, where $i,j\in [n]$, and the diagonal action $\sigma(x_{i,j}) = x_{\sigma(i),\sigma(j)}$. Here $k^*$ would be the maximum number of different indices appearing in a monomial, e.g., $x_{1,2}x_{2,3}$ would necessitate $k^*\geq 3$. We will explore the consequences for flag algebras~\cite{Razborov2007FlagAlgebras} through~\cite{Raymond2016Hypercube} in future work.
\end{remark}

\begin{remark}
We note that the bound on $n$ is sharp: Consider as a small example
\[
 V_n=\{x_i,x_i^2:1\leq i\leq n\},
 \qquad
 E_n=\bigl\{\{x_i,x_j^2\}:i\neq j\bigr\},
\]
hence $k^* = 1$. Here, $H_2$ is chordal, whereas its extension $H_3$
is a chordless cycle of length six. Actually, one can similarly show that the bound is sharp for every $k^* \in \N$.

For a more detailed treatment of chordal stability, especially for induced subgraphs of
single monomial orbits $H_n[O(m)]$, we refer to \cite{Schmucker2025}. In particular, using the proof of Theorem~\ref{thm:stability}, one can strengthen \cite[Lemma 3.43]{Schmucker2025} towards the improved bound $n \geq 2k^* + 1 - q$, where $q$ is the number of indices in the support of $m$ that are present in each monomial in its connected component of $H_n[O(m)]$.
\end{remark}

\section{Comparison with Term Sparsity in Symmetry-Adapted Bases}  \label{sec:comparison}

In this section, we compare our approach for combining term sparsity and symmetry exploitation with the recently developed approach in~\cite{klep2025exploitingtermsparsitysymmetryadapted} for achieving the same goal of exploiting both structural properties.

The core difference between the two algorithms is the following: In~\cite{klep2025exploitingtermsparsitysymmetryadapted} first a symmetry adapted basis is computed and then TSP graphs in this basis are constructed for each isotypic component. In our case we first construct one single TSP graph with monomial orbits and edge orbits for the objective and each constraint, perform symmetric chordal extensions, determine the maximal cliques and afterwards apply symmetry reduction for each clique separately. As we saw for instance in the example in Section~\ref{sec:running_example}, the cliques do not necessarily have the full symmetry $G$, and we also perform symmetry reduction with respect to subgroups of $G$, in contrast to~\cite{klep2025exploitingtermsparsitysymmetryadapted}, where the symmetry adapted basis is computed with respect to the entire symmetry group.

The following example, given in~\cite[Section 3.3]{klep2025exploitingtermsparsitysymmetryadapted}, should give an idea that either approach can give the smaller SDP, depending on the problem structure, the choice of the chordal extensions and whether squares are included or not.

\begin{example} \label{ex:comparison}
    Suppose we want to minimize
    \begin{equation*}
        f = 1 + \sum_{i = 1}^n x_i + \sum_{i = 1}^n x_i^2 + 2 \sum_{i < j} x_i x_j + \sum_{i=1}^n x_i^4
    \end{equation*}
    for $n = 3$, as in \cite[Section 3.3]{klep2025exploitingtermsparsitysymmetryadapted}.

    The term sparsity graphs for both approaches are shown in Figure~\ref{fig:ex:comparison}. The authors in~\cite{klep2025exploitingtermsparsitysymmetryadapted} construct a graph for the trivial representation corresponding to the Specht module~$\mathbb{S}^{(3)}$ and a graph for the reflection representation corresponding to~$\mathbb{S}^{(21)}$ (the multiplicity of the sign representation is 0 in this case). They obtain an SDP of size $3_1 2_2 1_1$ before any chordal extension and $4_1 2_1 1_1$ after choosing the block closure as chordal extension, and their algorithm stabilizes at this point.

    In our case the TSP graph is also already chordal after the initial construction with cliques
    \begin{align*}
         & K_1^{(1)} = \{1, x_1x_2\},~ K_2^{(1)} = \{1, x_1x_3\},~ K_3^{(1)} = \{1, x_2x_3\},\\
         & K^{(2)} = \O{1} \sqcup \O{x_1},\\
         & K^{(3)} = \O{1} \sqcup \O{x_1^2},
    \end{align*}
    where $K_1^{(1)}$, $K_2^{(1)}$, $K_3^{(1)}$ are equal up to $S_3$-symmetry, hence they contribute a single block of size 2. After symmetry reduction, both $K^{(2)}$ and $K^{(3)}$ have one block of size 2 and one of size 1, therefore we initially get a smaller SDP of size $2_3 1_2$. However, after block closure our TSP graph is complete, hence we get the SDP size $4_1 3_1$ that we would also get by just exploiting symmetries, resulting in a larger SDP than above in~\cite{klep2025exploitingtermsparsitysymmetryadapted}. We note that in this case all these relaxations numerically obtain the true global minimum $f^* \approx 0.7522$.

    \begin{figure}[htbp]
        \centering
        \includegraphics[width=\textwidth]{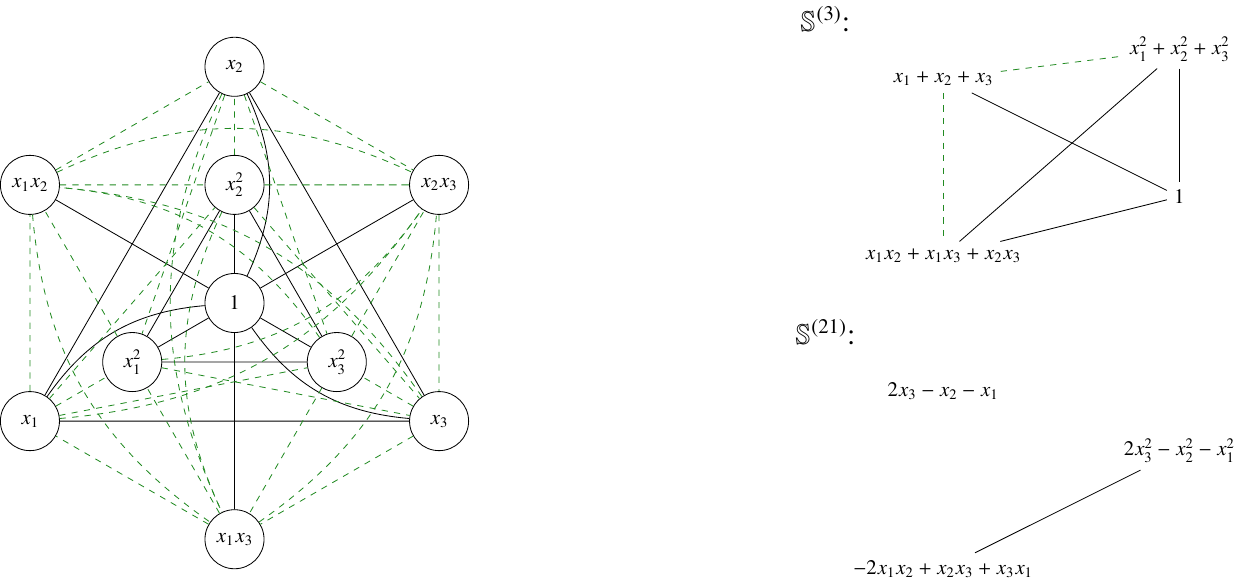}
        \caption{Term sparsity graphs with block closure (dotted \textcolor{ForestGreen}{green} edges) for the approach in~\cite{klep2025exploitingtermsparsitysymmetryadapted} (right) and the approach described in this paper (left).}
        \label{fig:ex:comparison}
    \end{figure}
\end{example}

\begin{remark}
    In general, the approach in~\cite{klep2025exploitingtermsparsitysymmetryadapted} is not independent of the choice of the symmetry adapted bases. Consider as a small example the action of $S_2$ on the variables $x_1, x_2, x_3, x_4$ by simultaneously swapping $x_1 \leftrightarrow x_2$ and $x_3 \leftrightarrow x_4$. A possible basis for the isotypic component corresponding to the sign representation is given by $x_1 - x_2$ and $x_3 - x_4$, and there is an edge between them whenever $\{x_1 x_3, x_1 x_4, x_2 x_3, x_2 x_4\}$ intersects the current support. However, if we choose the basis $x_1 - x_2 + x_3 - x_4$ and $x_1 - x_2 - x_3 + x_4$, there is an edge whenever $\{x_1^2, x_2^2, x_3^2, x_4^2, x_1 x_2, x_3 x_4\}$ intersects the current support.
\end{remark}

\section{Computational Results}\label{sec:computational}

In this section we report some computational results for symmetric polynomial optimization problems that we obtained using our method. We compare symmetric term sparsity with the dense relaxation with symmetry reduction alone and briefly investigate the orbit selection strategy in Algorithm~\ref{alg:Symmetric_Chordal_Extension} (Remark~\ref{rem:simplicial}).

The algorithm is implemented for the case $G = S_n$ for both constrained and unconstrained optimization in the Julia package \texttt{SymmetricTermSparsity.jl}, which relies on \texttt{FlagSOS.jl}~\cite{Brosch2022thesis}, that is used for the symmetry reduction part and can handle symmetric optimization problems with up to infinitely many variables $n$. For solving the resulting SDPs we used the solver \texttt{Mosek}~\cite{mosek} and the modeling language \texttt{JuMP}~\cite{dunning2017jump}. All numerical experiments were conducted on a laptop equipped with an Intel Core Ultra 7 265U processor and 32 GB of RAM, running Ubuntu 24.04.4 LTS.

\paragraph{Instances and Measures.} As an example, we focus on symmetric instances of the form \begin{equation} \label{eq:bivariate}
\min_{x \in B_1(0)} f(m^{(n)}_{\lambda_1}(x), m^{(n)}_{\lambda_2}(x)),
\end{equation}
where $f$ is a low-degree, potentially dense and not necessarily symmetric polynomial in two variables, and $m^{(n)}_{\lambda_1}, m^{(n)}_{\lambda_2}$ are \emph{monomial means} corresponding to the partitions~$\lambda_1$ and~$\lambda_2$, minimized over the unit ball $B_1(0) \coloneqq \{x \in \R^n \mid \|x\|_2^2\leq 1\}$.

For a partition $\lambda=(\lambda_1,\ldots,\lambda_n)$, padded with zeros to have length $n$, the \emph{monomial mean} corresponding to $\lambda$ is defined by
\[
m_{\lambda}^{(n)}\coloneqq\frac{M_{\lambda}^{(n)}}{M_{\lambda}^{(n)}(1,\dots,1)},\qquad
M_{\lambda}^{(n)}(x_1,\ldots,x_n)\coloneqq\sum_{\alpha\in\O{\lambda}}x^\alpha,
\]
where $\O{\lambda}$ denotes the $S_n$-orbit of $\lambda$, i.e., the set of distinct permutations of $(\lambda_1,\ldots,\lambda_n)$. For example, for $\lambda=(2,1,0)$ and $n=3$, $m_{(2,1)}^{(3)}
    =\frac{1}{6}(x_1^2x_2+x_1^2x_3+x_2^2x_1
     +x_2^2x_3+x_3^2x_1+x_3^2x_2)$.

The \emph{orbit density} $\rho$ of an instance $f(m^{(n)}_{\lambda_1}, m^{(n)}_{\lambda_2})$ is the fraction of all monomial orbits of degree at most $d=\deg(f(m^{(n)}_{\lambda_1}, m^{(n)}_{\lambda_2}))$ that occur in the support. As discussed in Section~\ref{sec:S_n}, the complexity of such symmetric instances is essentially independent of the number of variables $n$. Throughout, we choose relaxation order $t=d/2$ and sparse order $s=1$.

In particular, we are interested in whether instances with this kind of \emph{structured sparsity} can be more efficiently solved than ``random'' ones of the form $f = \sum_{\lambda} c_\lambda m_{\lambda}^{(n)}$ with the same orbit density. Related forms of sparsity have been investigated through dependence on a few power sums~\cite{riener2016symmetric} and on a few linear combinations of elementary symmetric polynomials
~\cite{RienerSchabert2024}.

It is known that the running time of classical interior point methods for solving SDPs depends cubically on the sizes of the blocks (see, e.g.,~\cite{NesterovNemirovskii1994}), hence we look, besides actual running times and the maximum block size $b_{\max}$, at the quantity $\sum_{i=1}^k b_i^3$, where $b_1, \dots, b_k$ are the sizes of the blocks in the SDP after symmetry reduction.

\paragraph{Results.} First, we want to demonstrate that the SDPs resulting from our algorithm that exploits both symmetries and term sparsity can often be significantly cheaper to solve than the corresponding dense relaxation with symmetry reduction only. For this, we generate very sparse polynomials of the form~\eqref{eq:bivariate}, where $f$ is a quadratic polynomial and the partitions $\lambda_1$, $\lambda_2$ are chosen such that the total degree $d$ is $20$. The results are given in Table~\ref{tab:dense-sparse-high-degree}. We see that the sparse relaxation reduced $b_{\max}$ from $296$ to $88$ on all $5$ instances, and the total running time (including graph constructions, SDP assembly, and solving the SDP) reduces by a factor of about $5$. Nevertheless, the sparse hierarchy provides a bound that is equal or very close to the dense bound already at the first sparse order $s = 1$.

\begin{table}[tbp]
  \centering
  \small
  \renewcommand{\arraystretch}{1.1}
  \caption{Dense and sparse relaxations for structured symmetric
    polynomials of the form~\eqref{eq:bivariate} of degree \(d = 20\) in \(n = 30\) variables.
    Both methods exploit symmetry, the sparse method additionally uses
    term sparsity with the symmetry-promoting strategy (see Remark~\ref{rem:simplicial}).}
  \label{tab:dense-sparse-high-degree}
  \begin{tabular}{@{}rlrrrr@{}}
    \toprule
    Orbit density $\rho$ (\%) & Method & Bound & Time (s)
      & \(\max_k b_k\) & \(\sum_k b_k^3\) \\
    \midrule
    0.07 & Dense & \(-0.4391\) & 341.46 & 296 & \(1.00 \times 10^{8}\) \\
           & Sparse & \(-0.4391\) & 56.59 & 88 & \(4.14 \times 10^{6}\) \\
    \addlinespace
    0.07 & Dense & \(-36.3685\) & 398.93 & 296 & \(1.00 \times 10^{8}\) \\
           & Sparse & \(-36.3685\) & 60.93 & 88 & \(4.19 \times 10^{6}\) \\
    \addlinespace
    0.15 & Dense\(^{\dagger}\) & --- & 600.70 & 296 & \(1.00 \times 10^{8}\) \\
           & Sparse & \(-0.3214\) & 47.67 & 88 & \(4.40 \times 10^{6}\) \\
    \addlinespace
    0.18 & Dense & \(-2.2060\) & 324.10 & 296 & \(1.00 \times 10^{8}\) \\
           & Sparse & \(-2.2060\) & 65.70 & 88 & \(7.83 \times 10^{6}\) \\
    \addlinespace
    0.52 & Dense & \(-0.0038\) & 290.79 & 296 & \(1.00 \times 10^{8}\) \\
           & Sparse & \(-0.0041\) & 90.36 & 88 & \(1.46 \times 10^{7}\) \\
    \bottomrule
  \end{tabular}

  \medskip
  \begin{minipage}{\linewidth}
    \footnotesize
    \(^{\dagger}\)~\texttt{TIME\_LIMIT} (10 min)
  \end{minipage}
\end{table}

\begin{remark}
We note that we have used the full monomial basis and we have included all squares in the initial supports of the term sparsity graphs (see~\eqref{eq:init_supp}), which is problematic for higher degrees $d$, no matter how sparse the instance is. Further reductions are possible by choosing a smaller basis and/or ignoring some of the diagonal squares in~\eqref{eq:init_supp}, at the cost of potentially obtaining weaker bounds. We did not apply this here, but we emphasize that if one wants to solve higher degree instances one can use ideas as (for instance) in~\cite{klep2025exploitingtermsparsitysymmetryadapted,Permenter2014basis,Wang2020ChordalTSSOSAM,AhmadiDashHall2017,PelleritiEtAl2026} and combine symmetric term sparsity with those.
\end{remark}

For the experiments in Table~\ref{tab:dense-sparse-high-degree} we used a \emph{symmetry-promoting} strategy for the sparse relaxation, that is, each simplicial orbit chosen for the orbit PEO (see Remark~\ref{rem:simplicial}) is complete, i.e., all maximal cliques have the full $S_n$-symmetry. We want to compare this strategy with the opposite \emph{sparsity-promoting} one that chooses orbits with maximum number of connected components to be made simplicial, hoping to add few edge orbits in total, at the cost of potentially having cliques with ``broken'' symmetries, that is, cliques that are invariant only under a subgroup of~$S_n$.

\begin{figure}[tbp]
    \centering
    \begin{minipage}[c]{0.42\linewidth}
        \includegraphics[width=\linewidth]{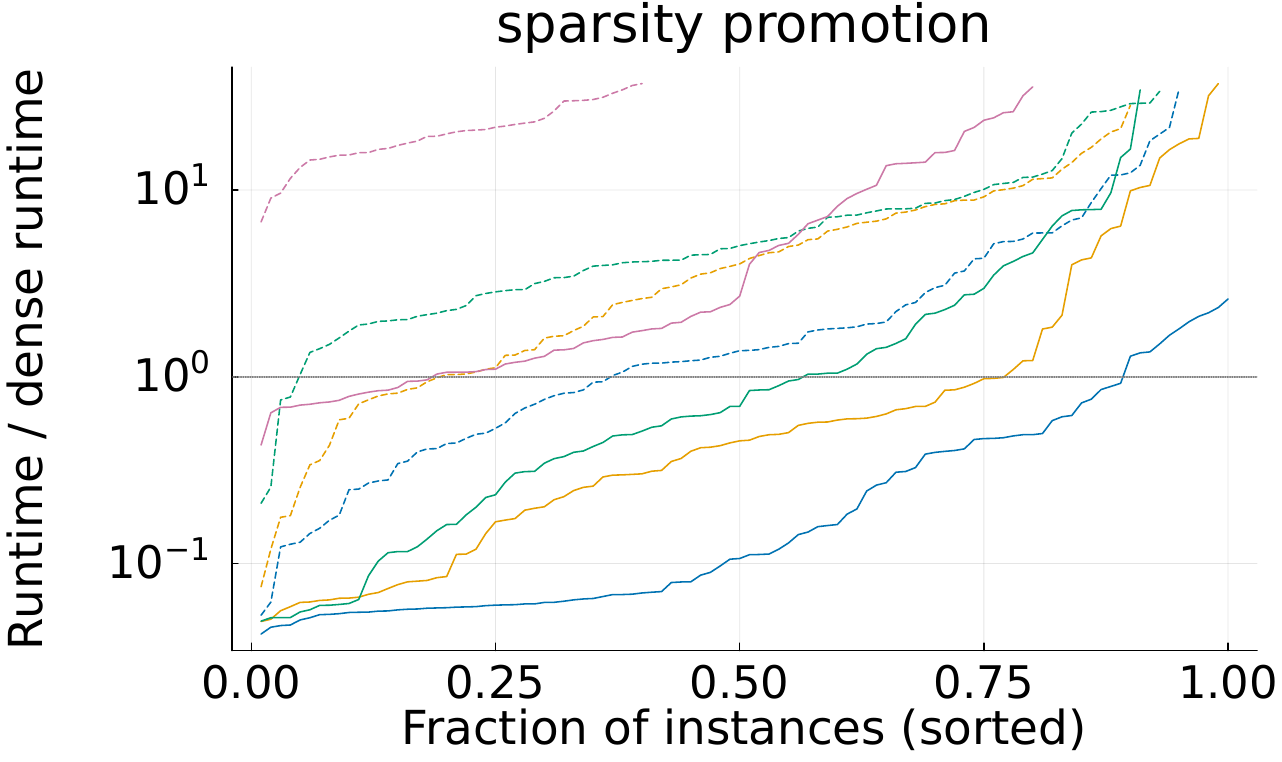}
    \end{minipage}\hfill
    \begin{minipage}[c]{0.42\linewidth}
        \includegraphics[width=\linewidth]{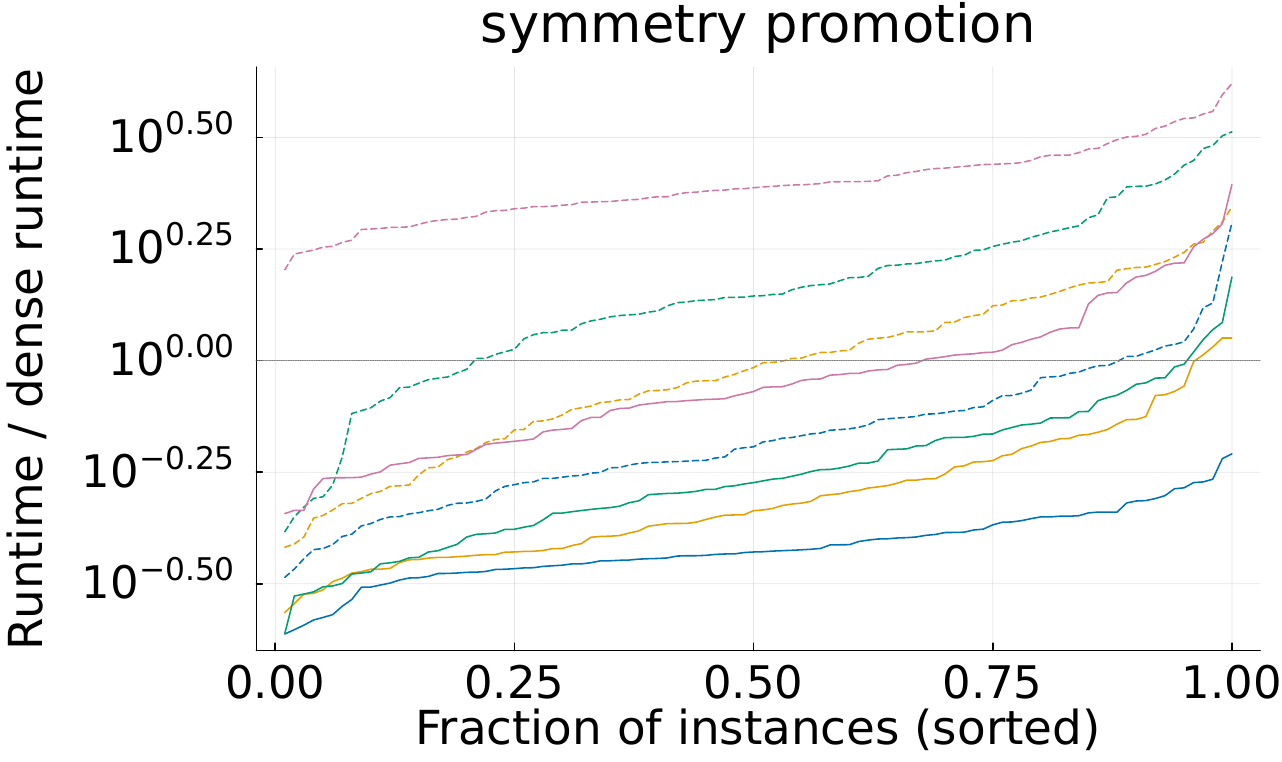}
    \end{minipage}\hfill
    \begin{minipage}[c]{0.14\linewidth}
        \includegraphics[width=\linewidth]{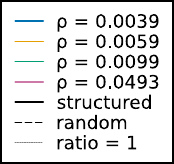}
    \end{minipage}
    \caption{Sorted runtime ratios relative to the corresponding dense relaxation for structured (solid) and random instances (dashed) with different orbit densities~$\rho$, using sparsity promotion (left) and symmetry promotion (right). Ratios below 1 (gray line) indicate smaller runtimes than for the dense relaxation. For sparsity promotion, some instances hit the time limit (1 min per instance) and are therefore not visible.}
    \label{fig:bivariate-promotion}
\end{figure}

For this we generate $100$ instances of the form~\eqref{eq:bivariate}, where $f$ again is quadratic, the total degree $d$ is $14$, and $n = 30$, for each of the four different orbit densities $\rho$ between $0.4\%$ and $5\%$. Each instance is solved once for the symmetry-promoting and the sparsity-promoting strategy, and the full running time is compared to the running time of the respective dense relaxation (with symmetry reduction). The corresponding performance profiles are given in Figure~\ref{fig:bivariate-promotion} (note the different scaling), where we see that the symmetry-promoting strategy gives good reductions on average, but the effect decreases as expected if the orbit density $\rho$ is increased. For the sparsity-promoting method we see, however, a worse behavior: It can give reductions in running time, but typically it seems that the broken symmetries produce SDPs that are even larger than the dense ones, hence the ratios are often substantially greater than one. It remains an open question how to efficiently incorporate sparse strategies that can have symmetry-broken cliques.

In Figure~\ref{fig:bivariate-promotion} we also compare the effect of structured sparsity. For each instance we additionally generate a ``random'' instance of the form $f = \sum_{\lambda} c_\lambda m_{\lambda}^{(n)}$ with the same orbit density~$\rho$ and compute again the ratio of the running time against the corresponding dense relaxation. It turns out, as visible in Figure~\ref{fig:bivariate-promotion} by comparing the solid and dashed lines, that for both methods (sparsity and symmetry promoting) the structured instances typically show greater relative speedup than the random ones.

\section{Conclusion \& Outlook}\label{sec:conclusion}
In this paper, we developed a framework for exploiting term sparsity and symmetry simultaneously in polynomial optimization. Instead of first passing to a symmetry-adapted basis as in~\cite{klep2025exploitingtermsparsitysymmetryadapted}, we preserve the symmetry of the original term-sparsity graphs throughout the chordal- and support-extension steps. This makes it possible to combine the decomposition induced by term sparsity with representation-theoretic symmetry reduction on the resulting maximal cliques.

There are several natural directions for future work. One question is how to design better heuristics for symmetry-preserving chordal extensions that balance sparsity, symmetry, and the quality of the resulting relaxation. It would also be interesting to combine the present framework with other structural properties such as correlative sparsity. Beyond the symmetric group, the method applies in principle to arbitrary finite symmetry groups, and developing efficient implementations for other important group actions is another promising direction. Applications in areas such as extremal combinatorics also appear attractive, since large highly symmetric polynomial optimization problems arise naturally there~\cite{Raymond2016Hypercube} and may benefit substantially from combining symmetry reduction with term sparsity.

As discussed in Section~\ref{sec:comparison}, the sizes of
the SDPs obtained by the symmetry-first
approach~\cite{klep2025exploitingtermsparsitysymmetryadapted} and the
sparsity-first approach developed here depend on the instance and
the algorithmic choices. This motivates the development of hybrid
methods that combine the advantages of both approaches. One possible
direction is to refine the construction according to isotypic types.
For a $G$-invariant TSP graph, one could create a copy for each
irreducible representation $U_\lambda$ of $G$ and remove every
monomial orbit $\O{m}$ for which $U_\lambda$ has multiplicity zero in
the permutation module $\R\{\O{m}\}\coloneqq\operatorname{span}_{\R}\{\O{m}\}$.
The symmetric chordal extension algorithm could then be applied
separately to each copy.
Such a refinement could yield smaller SDPs while
remaining independent of the choice of a symmetry-adapted basis.
We leave the development and analysis of these hybrid relaxations
to future work.

\section*{Acknowledgments}

We thank Angelika Wiegele, Tobias Metzlaff, and Cordian Riener for fruitful discussions and suggestions for improving this paper.

\setlength{\intextsep}{5pt}%
\setlength{\columnsep}{5pt}%
\begin{wrapfigure}{R}{0.12\linewidth}
\vspace{-.5\baselineskip}%
\centering%
\href{https://doi.org/10.3030/101272610}{%
\includegraphics[width=0.9\linewidth]{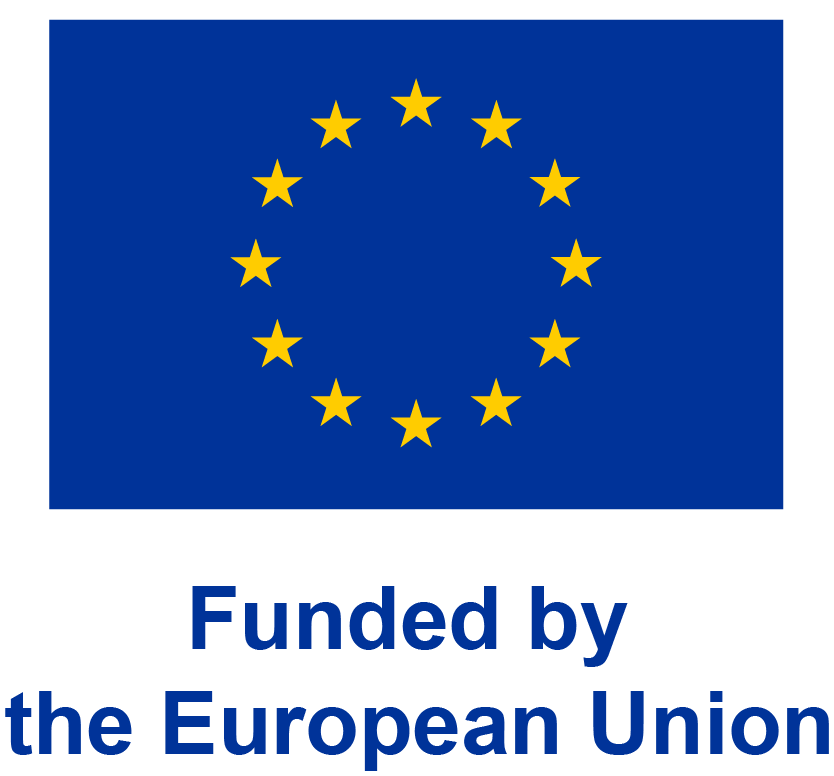}%
}
\end{wrapfigure}
Daniel Brosch~was funded by the European Union's Horizon Europe research
and innovation programme under the Marie Skłodowska-Curie grant agreement
No.~101272610.

This research was funded in whole or in part by the Austrian Science
Fund (FWF) [10.55776/PIN6529523]. For open access purposes, the authors
have applied a CC BY public copyright license to any author-accepted
manuscript version arising from this submission.

\section*{AI Disclaimer}
This paper is based on the second author's master's thesis~\cite{Schmucker2025}.
The authors independently prepared an initial draft of approximately
50 pages. ChatGPT 6 Astra and Claude Fable 5.2 were subsequently used to assist in
restructuring this draft (following our detailed instructions) into its present form, checking for mathematical errors, optimizing the speed of our code, and generating additional computational test instances. ChatGPT 6.2 Astra also improved the bound in Theorem~\ref{thm:stability} from $3k^*$ to $2k^* + 1$. Besides that, all theoretical results were obtained by the authors, who take full responsibility for the content of this paper.

\hphantom{a} \\
\hphantom{a}

\clearpage

\appendix
\section{Proofs for Section \ref{sec:chordal_graphs_and_automorphisms}}\label{app:graphs}

\begin{proof}[Proof of Lemma~\ref{lem:single_chordal_orbit}]
    The \emph{if} part is clear. For the \emph{only if} part we know that there exists a simplicial vertex $w_0 \in O(v)$ \cite{Dirac1961}. As orbits are vertex-transitive, we find that every vertex $w \in O(v)$ is simplicial.

    Let the connected components of $H[\O{v}]$ be $C_1$, \dots, $C_m$. As $H[\O{v}]$ is vertex-transitive, all these components consist of the same number of vertices $l \in \N$. As all vertices in $O(v)$ are simplicial, all closed neighborhoods in $H[C_i]$ for $i \in [m]$ are cliques and hence all connected components are cliques as well.

    To see that the action of $G$ on the set of components $\mathcal{C}$ is transitive, let $C_i$, $C_j \in \mathcal{C}$ and $v_i \in C_i$, $v_j \in C_j$. By vertex-transitivity there is $\sigma \in G$ with $\sigma(v_i) = v_j$. But as graph automorphisms map edges to edges and non-edges to non-edges we get that $\sigma(C_i) = C_j$ and therefore the desired claim.
\end{proof}

\begin{proof}[Proof of Corollary~\ref{cor:single_chordal_orbit}]
A connected vertex-transitive graph is a single component of one vertex orbit, so Lemma~\ref{lem:single_chordal_orbit} makes it complete.
\end{proof}

\begin{proof}[Proof of Theorem~\ref{lem:two_chordal_orbits}]
    By Lemma \ref{lem:single_chordal_orbit} we know that $H[C^{(i)}_1]$, \dots, $H[C^{(i)}_{r_i}]$ are complete for $i \in [l]$.

    To prove a) we look at $K^{(1)}_j = C^{(1)}_j \cup N(u_j)$. As $u_j$ is simplicial, $K^{(1)}_j$ is a maximal clique. By vertex-transitivity of $\O{v_1}$ all these cliques have the same size.

    We move to statements b) and c): By vertex-transitivity of $H[\O{v_1}]$, each component of $H[\O{v_1}]$ has to be connected to some component of each $H[\O{v_i}]$ for $i \in \{2, \dots, t\}$. But any component of $H[\O{v_1}]$ can only be connected to exactly one component in every neighbor $H[\O{v_i}]$, otherwise this would contradict the simpliciality of $\O{v_1}$. On the other hand, every component in $H[\O{v_i}]$ can be connected to more than one component in $H[\O{v_1}]$ and by vertex-transitivity of $H[O(v_i)]$ this is always the same number $k \in \N$. Therefore, $r_1 = kr_i$, so $r_i \mid r_1$. Applying this argument to induced subgraphs $H[O(v_{i_1}) \sqcup O(v_{i_2})]$ gives the remaining divisibility relations $r_{i_1} \mid r_{i_2}$ whenever $r_{i_1} \leq r_{i_2}$, for all $i_1, i_2 \in [t]\setminus\{1\}$.

    To see that the action on $\{K^{(1)}_1, \dots, K^{(1)}_{r_1}\}$ is transitive, note that for all $i$, $j \in [r_1]$ there is by Lemma \ref{lem:single_chordal_orbit} a $\sigma \in G$ such that $\sigma(C^{(1)}_i) = C^{(1)}_j$. As $\sigma$ is an automorphism we thus have $\sigma(K^{(1)}_i) = K^{(1)}_j$.

    By the same reasoning we get for $\sigma \in \stab{G}{C^{(1)}_j}$, i.e., $\sigma(C^{(1)}_j) = C^{(1)}_j$, that $\sigma(K^{(1)}_j) = K^{(1)}_j$ and therefore $\stab{G}{C^{(1)}_j} \subseteq \stab{G}{K^{(1)}_j}$. The other direction follows because any automorphism in $\stab{G}{K^{(1)}_j}$ maps vertices in $O(v_1)$ to vertices in $O(v_1)$ and therefore has to map $C^{(1)}_j$ to itself. This proves d).
\end{proof}

\begin{lemma} \label{lem:two_chordal_orbits2}
    Let $H = (V, E)$ with $V = \O{v_1} \sqcup \O{v_2}$ be chordal. If~$r_1 \geq r_2$ then $H[\O{v_1}]$ is simplicial.
\end{lemma}

\begin{proof}
    If there is no edge between $H[\O{v_1}]$ and $H[\O{v_2}]$, then both orbits are simplicial, therefore assume that $H[\O{v_1}]$ and $H[\O{v_2}]$ are connected.

    Assume that $\O{v_1}$ is not simplicial. Then there is a connected component of $H[\O{v_1}]$ which is connected to at least two components of $H[\O{v_2}]$. By vertex-transitivity of $H[\O{v_1}]$ we have that every component in $H[\O{v_1}]$ is connected to at least two components of $H[\O{v_2}]$, but every component in $H[\O{v_2}]$, where $\O{v_2}$ is simplicial, is connected only to one component in $H[\O{v_1}]$.
    It follows $r_1 < r_2$.
\end{proof}

\begin{corollary} \label{cor:two_chordal_orbits2}
    Let $H = (V, E)$ with $V = \O{v_1} \sqcup \O{v_2}$ be chordal, with at least one edge between the two orbits. Then $\O{v_1}$ and $\O{v_2}$ are simplicial if and only if $r_1 = r_2$.
\end{corollary}

\begin{proof}
If $r_1=r_2$, apply Lemma~\ref{lem:two_chordal_orbits2} in both directions. If both orbits are simplicial and adjacent, Theorem~\ref{lem:two_chordal_orbits} gives divisibility in both directions.
\end{proof}

\begin{remark}
    Note that Lemma \ref{lem:two_chordal_orbits2} does not generalize to more than two orbits. An easy counterexample is given by a ``cherry graph'' with three complete orbits $\O{v_1}$, $\O{v_2}$, and $\O{v_3}$, where $\O{v_1}$ is completely connected to both $\O{v_2}$ and $\O{v_3}$, but $\O{v_2}$ and $\O{v_3}$ are not connected. This graph is chordal, but $\O{v_1}$ is not simplicial.
\end{remark}

\begin{corollary} \label{cor:two_chordal_orbits}
    Let $H = (V, E)$ be chordal and let $\O{v_1}$ be simplicial and connected. Let $H[\O{v_2}], \dots, H[\O{v_{t}}]$ be the neighbors of $H[\O{v_1}]$. Then $H[\O{v_1} \sqcup \O{v_2} \sqcup \dots \sqcup \O{v_{t}}]$ is complete, and it is the maximal clique $K^{(1)}_1$ generated by $\O{v_1}$.
\end{corollary}

\begin{lemma} \label{lem:max_connected_components}
    Let $H = (V, E)$ be chordal with $\O{v_1} \sqcup \dots \sqcup \O{v_l} = V$. Then there is a simplicial orbit~$\O{v_j}$ with $r_j = \max_{i \in [l]} r_i$.
\end{lemma}

\begin{proof}
    Let $\O{v_k}$ be an orbit such that $H[\O{v_k}]$ has the maximum number of connected components $r \coloneqq \max_{i \in [l]} r_i$. Let $H'$ be the subgraph of $H$ induced by $\O{v_k}$ and all of its neighboring orbits. For those with $r$ components, include also all of their neighboring orbits in the induced subgraph $H'$. Repeat this process until no neighbors with~$r$ components are left. As $H$ is chordal, $H'$ has a simplicial orbit~$\O{v_j}$~\cite{Dirac1961}.
    Suppose $r_j < r$. $H[\O{v_j}]$ is by construction connected to some subgraph $H[\O{v_h}]$ with $r_h = r$. Consider $H[\O{v_j} \sqcup \O{v_h}]$. Lemma \ref{lem:two_chordal_orbits2} and Corollary \ref{cor:two_chordal_orbits2} would yield that $\O{v_h}$ is simplicial in $H[\O{v_j} \sqcup \O{v_h}]$ and $\O{v_j}$ is not, hence not in $H'$, contradiction. Therefore, $r_j = r$ and $H[\O{v_j}]$ is simplicial in $H'$ and hence in $H$.
\end{proof}

\begin{proof}[Proof of Corollary~\ref{cor:orbit_ordering}]
For a chordal graph, Lemma~\ref{lem:max_connected_components} guarantees a simplicial orbit with maximum component number. Delete it and repeat on the remaining induced graph. This gives an orbit PEO with nonincreasing component numbers. Conversely, any PEO on orbits expands to a PEO on vertices, hence $H$ is chordal.
\end{proof}

\section{Background on Symmetries and Symmetry Reduction}\label{app:symmetry}

Here, we give a brief introduction to symmetry reduction for polynomial optimization. For more detailed background information, we refer to~\cite{riener_exploiting_2013,Vallentin2009,mostrou2023symmetries}.

\paragraph{Actions of Groups on Polynomials and Moments.}

\begin{definition}
    Let $G$ be a group and $V$ a vector space over a field $K$. We say that $G$ \emph{acts} on $V$ (i.e.,\ $V$ is a \emph{$G$-module}), written $G\acts V$, via a multiplication $G\times V\to V$, $(\sigma,v)\mapsto \sigma v\coloneqq \rho(\sigma )v$, where $\rho\colon G\to\mathrm{GL}(V)$ is a group homomorphism, the corresponding \emph{$G$-representation}.
\end{definition}

For simplicity, we will assume that $G$ is finite and $\dim V = n< \infty$. The \emph{Reynolds} (i.e.,\ averaging) operator of a group action is $\reynolds{G}{v}\coloneqq \abs{G}^{-1}\sum_{\sigma \in G}\sigma  v$. The \emph{stabilizer subgroup} of a vector $v\in V$ is $\stab{G}{v}\coloneqq \{\sigma \in G\mid \sigma v = v\}$. The \emph{commutant algebra} of a representation of a subgroup $H\leq G$ is
\begin{align*}
    \commutant{\rho_{|H}} \coloneqq & \{X\in K^{n\times n}\mid X\rho(\sigma)=\rho(\sigma)X \quad \text{for all }\sigma\in H\}\\
    \cong \EndG{H}{V} \coloneqq &\{T\in \End{V}\mid T(\sigma v)=\sigma T(v) \quad \text{for all }\sigma\in H, v\in V\}.
\end{align*}

Consider now the special case where $G$ acts on the polynomial ring $V=\R[x]$ via a linear action on the variables. This induces an action on linear functionals~$L\colon \R[x]\to\R$ by
\[
(\sigma L)(f)\coloneqq L(\sigma^{-1}f),
\]
and, identifying moment vectors with their associated linear functionals, an action on moment vectors via $L_{\sigma(y)} = \sigma L_y$.

\begin{lemma}\label{lem:moment_permutation}
Let $G$ act on $\R[x]$ by linear substitutions in the variables,
and let $y=(y_\alpha)_{|\alpha|\leq 2t}$ be a truncated moment vector.
Let $r\in\{0,\ldots,t\}$ and $g\in\R[x]_{\leq 2(t-r)}$.
For $\sigma\in G$, let $P_{\sigma,r}$ be the matrix representing
the induced action on $\R[x]_{\leq r}$, i.e.,
\[
    P_{\sigma,r}^{\top}[x]_r=\sigma([x]_r).
\]
Then
\[
    M_r(g\,\sigma(y))
    =
    P_{\sigma^{-1},r}^{\top}
    M_r(\sigma^{-1}(g)y)
    P_{\sigma^{-1},r}.
\]
In particular,
\[
    M_r(gy)\succeq0
    \quad\Longleftrightarrow\quad
    M_r(\sigma(g)\,\sigma(y))\succeq0.
\]
\end{lemma}

\begin{proof}
We have
\begin{align*}
    M_r(g\,\sigma(y))
    &=L_{\sigma(y)}\bigl(g[x]_r[x]_r^\top\bigr)\\
    &=L_y\bigl(\sigma^{-1}(g)\,
               \sigma^{-1}([x]_r)\,
               \sigma^{-1}([x]_r)^\top\bigr)\\
    &=P_{\sigma^{-1},r}^{\top}
      M_r(\sigma^{-1}(g)y)
      P_{\sigma^{-1},r}.
\end{align*}
\end{proof}

\paragraph{Symmetry Reduction.}

Here, we consider polynomial optimization problems invariant under the action of a group~$G$. Special cases of this result already appear in~\cite{Riener2011, deLaat2016,klep2025exploitingtermsparsitysymmetryadapted,GatermannParillo2002}.

\begin{theorem}[Folklore] \label{thm:folklore}
    Let $f$ and $g_1,\ldots,g_m$ be polynomials in $\R[x]$. Let $G$ act on $\R[x]_{\leq t}$ by graded algebra homomorphisms of $\R[x]$ (i.e., via linear substitutions in the variables).  Consider a polynomial optimization problem
    \begin{align*}
        \inf_x\, f(x) \quad \text{s.t. } g_i(x) \geq 0 \quad \text{for }i=1,\ldots,m,
    \end{align*}
    which is \emph{invariant} under the action of $G$ in the sense that, for all $\sigma \in G$,
    \begin{equation*}
        \sigma (f) = f
    \end{equation*}
    and
    \begin{equation*}
        \{g_1,\ldots, g_m\} = \{\sigma (g_1),\ldots, \sigma (g_m)\}.
    \end{equation*}
    We assume that $G$ acts on $[x]_t$ orthogonally\footnote{This is w.l.o.g., we can always work in a suitable basis which is orthonormal for a $G$-invariant inner product.}, i.e. $P_\sigma^\top = P_\sigma^{-1}$ for all $\sigma\in G$.

    Then, for any $y$ feasible for $f_{\t{mom}}^{(t)}$, there exists a~$G$-invariant truncated vector of moments~$y^\star$ with the same objective value. Furthermore, the corresponding moment matrix $M_t(y^\star)$ lies in the commutant algebra~$\commutant{\rho} \cong \EndG{G}{\RR[x]_t}$, and each localizing matrix $M_{t-d_j}(g_jy^\star)$ lies in the commutant of the stabilizer, $\EndG{\stab{G}{g_j}}{\RR[x]_{t-d_j}}$. If $\sigma(g_i)=g_j$, then $d_i=d_j$ and $M_{t-d_i}(g_iy^\star) = P_{\sigma,t-d_i}^\top M_{t-d_i}(g_jy^\star)P_{\sigma,t-d_i}$, i.e.\ we only need to consider one localizing matrix for each orbit of constraints.

    Equivalently, any sums-of-squares certificate
    \begin{equation*}
        f - \lambda = \sigma_0 + \sum_i g_i\sigma_i
    \end{equation*}
    can be written in the form
    \begin{equation*}
        f - \lambda = \tilde\sigma_0 + \reynolds G {\sum_{i\in I} g_i\tilde \sigma_i},
    \end{equation*}
    where $\tilde\sigma_0$ is a sum-of-squares invariant under~$G$, the set~$\{g_i\mid i\in I\}$ forms a set of representatives of the orbits of constraints, and the~$\tilde\sigma_i$ are sums-of-squares invariant under~$\stab{G}{g_i}$.

\end{theorem}
\begin{proof}
    We first consider the moment problem. Let~$y$ be feasible for $f_{\t{mom}}^{(t)}$, i.e.,\ $y_0=1$, $M_t(y)\succcurlyeq 0$, $M_{t-d_i}(g_iy)\succcurlyeq 0$ for all $i$. Then, by Lemma~\ref{lem:moment_permutation}, $\sigma(y)$ is feasible as well, and $L_{\sigma(y)}(f) = L_y(\sigma^{-1}f) = L_y(f)$. As $f_{\t{mom}}^{(t)}$ is a convex optimization problem with a linear objective, averaging over all choices of $\sigma$ gives $y^\star = \reynolds{G}{y}$, which is a $G$-invariant truncated moment vector. The remaining properties follow immediately from Lemma~\ref{lem:moment_permutation}. %

    The sum-of-squares side follows analogously. Assume we are given an SOS-certificate $f - \lambda = \sigma_0 + \sum_{i=1}^m g_i\sigma_i$. Then, by linearity of the Reynolds operator, we have
    \begin{align*}
        f - \lambda &= \reynolds{G}{f-\lambda} = \reynolds{G}{\sigma_0} + \reynolds{G}{\sum_{i=1}^m g_i \sigma_i}\\
        &= \reynolds{G}{\sigma_0} + \reynolds{G}{\sum_{i=1}^m \reynolds{\stab{G}{g_i}}{g_i \sigma_i}}\\
        &= \reynolds{G}{\sigma_0} + \reynolds{G}{\sum_{i=1}^m g_i\reynolds{\stab{G}{g_i}}{\sigma_i}},
    \end{align*}
    since, for any subgroup $H\leq G$,
    \begin{equation*}
        \reynolds{G}{\reynolds{H}{f}} = \reynolds{G}{f}
    \end{equation*}
    and
    \begin{equation*}
        \reynolds{H}{gf} = g\reynolds{H}{f}
    \end{equation*}
    whenever $g$ is $H$-invariant.

    For every $i\in I$, let $O_i$ denote the indices of constraints in the orbit of $g_i$ and choose
    $\tau_j\in G$ such that $\tau_j(g_i)=g_j$ for every $j\in O_i$. Set
    \[
        \bar{\sigma}_i
        \coloneqq
        \frac{1}{|O_i|}
        \sum_{j\in O_i}
        \reynolds{\stab{G}{g_i}}{\tau_j^{-1}(\sigma_j)}.
    \]
    Then $\bar{\sigma}_i$ is a sum of squares invariant under
    $\stab{G}{g_i}$, and
    \[
        \sum_{j\in O_i}\reynolds{G}{g_j\sigma_j}
        =
        |O_i|\reynolds{G}{g_i\bar{\sigma}_i}.
    \]
    Consequently, the desired certificate is obtained by setting
    \[
        \tilde{\sigma}_0=\reynolds{G}{\sigma_0},
        \qquad
        \tilde{\sigma}_i=|O_i|\bar{\sigma}_i.
    \]
\end{proof}

\begin{remark}
    We can slightly strengthen Theorem~\ref{thm:folklore}: we do not need to require that the constraints $g_i$ form complete orbits, as long as the feasible set is $G$-invariant. It is enough to consider a subset $I\subseteq [m]$ of constraints such that
    \begin{align*}
        \{x\in \R^n\mid g_i(x)\geq 0 \text{ for }i=1,\ldots,m\} = \{x\in \R^n\mid \sigma(g_i)(x)\geq 0 \text{ for }i\in I, \sigma\in G\}.
    \end{align*}
    But here we may obtain inequivalent relaxations depending on the choice of $I$.
\end{remark}

\paragraph{Block-Diagonalization.}
We give a short introduction to block-diagonalization, the next step for symmetry reduction after applying Theorem~\ref{thm:folklore}. As it is not too relevant for this paper, and we only apply block-diagonalization for cases well understood in the literature, we will only give the main idea here. For more background on representation theory we refer to~\cite{Sagan2001symmetricgroup,serre1977representations}.

Let $G$ be a finite group and $V$ a finite-dimensional $G$-module over $\CC$ with representation~$\rho$. Then we can simultaneously block-diagonalize the commutant $\commutant{\rho}\cong \EndG{G}{V}$. We call a $G$-module $W$ \emph{irreducible} if its only submodules are $\{0\}$ and $W$ itself. By \emph{Maschke's theorem} we can decompose $V$ into a direct sum of irreducible sub-modules
\begin{equation}\label{eq:Maschke}
    V = \bigoplus_{i=1}^k \bigoplus_{j=1}^{m_i} V_{ij} \cong \bigoplus_{i=1}^k m_i S_i,
\end{equation}
where $V_{ab}\cong V_{cd}$ if and only if $a=c$, and the $S_i$ form a representing set of irreducible modules of $G$. We set $t_i=\dim S_i$. From \emph{Schur's lemma} it follows immediately that, for $i\neq j$, we have
\begin{equation*}
    \EndG{G}{2S_i} = \EndG{G}{S_i\oplus S_i} \cong \CC^{2\times 2}\otimes I_{t_i} \cong \CC^{2\times 2},
\end{equation*}
and
\begin{equation*}
    \EndG{G}{S_i\oplus S_j} \cong \CC I_{t_i} \oplus \CC I_{t_j} \cong \CC\oplus \CC.
\end{equation*}
Applying the equations repeatedly to the decomposition of Maschke's theorem we find
\begin{equation*}
    \commutant{\rho}\cong \bigoplus_{i=1}^k \CC^{m_i\times m_i}.
\end{equation*}

Picking a so-called \emph{symmetry adapted basis} of $V$ which respects the decomposition into irreducibles computes this block-diagonalization explicitly. Especially in the case of $S_n$ acting canonically on $n$ variables, the symmetry adapted basis is well understood~\cite{BlekhermanRiener2021,riener_exploiting_2013,mostrou2023symmetries} and can be computed efficiently~\cite{Gijswijt2009blockdiagonalization,Polak2019thesis}.

\subsection{Symmetry Adapted Basis for the Example}\label{app:running_bases}

For the cliques in Section~\ref{sec:running_example}, the following basis realizes the stated real isotypic decomposition.
\begin{center}
\begin{tabular}{cccl}
\toprule
clique & type & PSD block size & symmetry adapted basis\\\midrule
$K^{(1)}$ & trivial &  4 & $1,\ x_1x_2+x_3x_4,\ x_2x_4,\ x_1^2+x_3^2$\\
& sign & 2 & $x_1x_2-x_3x_4,\ x_1^2-x_3^2$\\\midrule
$K^{(2)}$ & trivial &  1 & $x_1+x_2+x_3+x_4$\\
& sign & 1  & $x_1-x_2+x_3-x_4$\\
& rotation &  1 & $x_1-x_3,\ x_2-x_4$\\\midrule
$K^{(3)}$ & trivial &  3   & $1,\ x_1x_3+x_2x_4,\ x_1^2+x_2^2+x_3^2+x_4^2$\\
& sign &  2 & $x_1x_3-x_2x_4,\ x_1^2-x_2^2+x_3^2-x_4^2$\\
& rotation &   1   & $x_1^2-x_3^2,\ x_2^2-x_4^2$\\\bottomrule
\end{tabular}
\end{center}
Here, the rotation blocks are scalar multiples of $I_2$, as the rotation representation occurs only once within each clique, hence they reduce to a single scalar inequality.

\section{Computational Details for Symmetric Chordal Extensions}\label{app:implementation}

Here, we elaborate on some computational details regarding the algorithm for symmetric chordal extensions (Algorithm~\ref{alg:Symmetric_Chordal_Extension}). We show how to make induced subgraphs of single monomial orbits chordal, how to make orbits simplicial, and finally how to obtain the maximal cliques needed for~\eqref{eqn:sym_tssos_constrained}.

\paragraph{Chordality of Single Orbits.} By Lemma~\ref{lem:single_chordal_orbit}, an induced subgraph $H[\O m]$ is chordal if and only if all its connected components are complete. Completing them adds whole edge orbits. Once this is done, their number can be computed without enumerating the components. This can be helpful in particular if one wants to decide on the next chosen simplicial orbit in Algorithm~\ref{alg:Symmetric_Chordal_Extension} using a criterion based on the number of cliques, for instance to promote sparsity of the term sparsity graphs.

\begin{lemma} \label{lem:nr_of_cliques}
    Let $H[O(m)]$ be chordal with total number of edges $\abs{E(O(m))}$ within $H[O(m)]$. Then the number of (disjoint) cliques $r$ in $H[O(m)]$ is given by
    \begin{equation*}
        r = \frac{\abs{O(m)}^2}{\abs{O(m)} + 2 \abs{E(O(m))}}.
    \end{equation*}
\end{lemma}

\begin{proof}
Let $v=|\O m|$. The $r$ components are cliques of equal size $v/r$, so $|E(\O m)|=r\binom{v/r}{2}=v(v/r-1)/2$. Rearranging gives the formula.
\end{proof}

\paragraph{Making Orbits Simplicial.} To make an orbit $\O{m_z}$ simplicial, we must ensure that, for every vertex $m \in \O{m_z}$, its neighborhood $N(m)$ forms a clique. By vertex-transitivity of $H[\O{m_z}]$, it is sufficient to enforce this condition for a single representative $m_0 \in \O{m_z}$.
For each missing edge in $N(m_0)$, we then add the entire corresponding edge orbit. Note however that this might add new neighbors of $m_0$, therefore this step has to be repeated until no new neighbors are added.

Alternatively, one can work directly at the level of edge orbits. Suppose that a vertex $m \in \O{m_z}$ has two neighbors $m_1, m_2 \in N(m)$ that are not adjacent. We then seek to relate the corresponding edge orbits $\O{\{m,m_1\}}$ and $\O{\{m,m_2\}}$ in such a way that this yields not only the orbit $\O{\{m_1,m_2\}}$, but also all other edge orbits between~$\O{m_1}$ and~$\O{m_2}$ obtained from one edge in $\O{\{m,m_1\}}$ and one in $\O{\{m,m_2\}}$.
This is formalized by the following notion of multiplication of edge orbits. To make this well-defined and not potentially creating orbits within $\O{m_z}$ we will multiply \emph{directed} edge orbits (see also Example \ref{ex:multiplication}) and afterwards add both directions of the resulting orbits (i.e. remove the direction again).

\begin{definition} \label{def:multiplication}
    Let $m, \Tilde{m}, m_1, m_2 \in V$ with $\Tilde{m} \in \O{m}$. The \emph{multiplication of the directed edge orbits $\O{(m_1, m)}$ and $\O{(\Tilde{m}, m_2)}$} is defined as
    \begin{equation*}
        \O{(m_1, m)} \ast \O{(\Tilde{m}, m_2)} \coloneqq \left\{\O{(m_1, \sigma(m_2))} ~|~ \sigma(\Tilde{m}) = m,\, \sigma \in G\right\}.
    \end{equation*}
\end{definition}

Actually, we can w.l.o.g. assume that $m = \Tilde{m}$ and hence
\begin{equation*}
    \O{(m_1, m)} \ast \O{(m, m_2)} = \left\{\O{(m_1, \sigma(m_2))} ~|~ \sigma \in \stab{G}{m}\right\}.
\end{equation*}
Therefore, $\O{(m_1, m_2)}$ always appears in the product. However, if $\stab{G}{m}$ is non-trivial we can have more (distinct) product edge orbits, and it holds $\abs{\O{(m_1, m)} \ast \O{(m, m_2)}} \leq \abs{\stab{G}{m}}$.

\begin{example} \label{ex:multiplication}
    Suppose $G = S_n$ with $n\geq4$ and consider the edge orbits $\O{\{x_1 x_2, x_2^2\}}$ and $\O{\{x_1 x_2, x_3^2\}}$. On the one hand,
    \begin{equation*}
        \O{(x_1 x_2, x_2^2)} \ast \O{(x_3^2, x_1 x_2)} = \{\O{(x_1 x_2, x_1 x_3)}, \O{(x_1 x_2, x_3 x_4)}\},
    \end{equation*}
    while on the other hand
    \begin{equation*}
        \O{(x_2^2, x_1 x_2)} \ast \O{(x_1 x_2, x_3^2)} = \O{(x_2^2, x_3^2)}.\footnote{For notational simplicity we omit the brackets $\{ \}$ when the cardinality of the product is 1.}
    \end{equation*}
    Depending on whether $\O{x_1^2}$ or $\O{x_1 x_2}$ should be made simplicial we choose either the first or the second variant. This is because if we make, for instance, $\O{x_1^2}$ simplicial, we do not have to add edge orbits within $H[\O{x_1^2}]$ as it consists already of complete connected components (by the previous step). Hence, the product $\O{(x_2^2, x_1 x_2)} \ast \O{(x_1 x_2, x_3^2)} = \O{(x_2^2, x_3^2)}$ is unnecessary for making $\O{x_1^2}$ simplicial.
\end{example}

With this multiplication in place, we can describe the procedure for making $H[\O{m_z}]$ simplicial directly on the level of the orbit graph. The following lemma tells us which edge orbits we have to add.

\begin{lemma} \label{lem:simplicial_orb}
    Let $H = (V, E)$ and let $\O{m_z}$ be an orbit in $H$ such that $H[\O{m_z}]$ is chordal. Consider the set
    \begin{equation*}
        \mathcal{E} \coloneqq \bigcup_{\substack{\O{(m_i, m_z)} \subseteq E\\
        \O{(m_z, m_j)} \subseteq E}} \O{(m_i, m_z)} \ast \O{(m_z, m_j)},
    \end{equation*}
    where each undirected edge is represented in both directions, and the union is taken over orbits $\O{(m_i, m_z)}, \O{(m_z, m_j)}$ such that $m_i, m_j$ are not both in~$\O{m_z}$. If every non-diagonal edge orbit in $\mathcal{E}$, after forgetting directions, is contained in $E$, then $\O{m_z}$ is simplicial.
\end{lemma}

\begin{proof}
    Every product $\O{(m_i, m_z)} \ast \O{(m_z, m_j)}$ contains all edge orbits that can be formed by going first an edge from $\O{(m_i, m_z)}$ and then one from $\O{(m_z, m_j)}$. When taking the union over all edge orbits, any two neighbors of $m_z$ are connected via at least one of these products, hence $m_z$ and therefore $\O{m_z}$ is simplicial. It is not necessary to multiply two edge orbits both lying in the chordal subgraph $H[\O{m_z}]$ because of Lemma \ref{lem:single_chordal_orbit}.
\end{proof}

The criterion is a closure condition on the current graph. A single iteration using only the original incident edge orbits is not enough in general, because, as noted above, new neighbors of $\O{m_z}$ might be created. Iterating the products until no missing edge orbit remains implements Line~2\ref{line1.7} of Algorithm~\ref{alg:Symmetric_Chordal_Extension}.

In the special case that $H[O(m_z)]$ has just one component, it is thanks to Corollary \ref{cor:two_chordal_orbits} much easier to make its neighborhood a clique, namely we just have to complete the subgraph induced by $O(m_z)$ and all its neighboring orbits in the remaining graph of $H[O(m_z)]$ (including edge orbits within these neighbor orbits).

\paragraph{Determining the Maximal Cliques.} As a byproduct of an orbit PEO of $H$, obtained by Algorithm~\ref{alg:Symmetric_Chordal_Extension}, we can determine the maximal cliques required in~\eqref{eqn:sym_tssos_constrained}. At every elimination step, choose a component $C$ of the simplicial orbit and a vertex $u\in C$. The candidate clique is $N[u] = C\cup N(u)$ in the remaining graph and its stabilizer is $\stab G C$ by Theorem~\ref{lem:two_chordal_orbits}.

A candidate may be contained (up to symmetry) in a clique generated at an earlier step, and can be therefore discarded. The surviving candidates give a set of representatives of all maximal cliques of $H$.

\clearpage

\printbibliography

\end{document}